\documentclass[11pt]{amsart}
\usepackage[margin=1.1in]{geometry}
\usepackage{amsmath,amssymb,amsthm,mathtools,booktabs}
\usepackage[colorlinks=true,linkcolor=blue,citecolor=blue]{hyperref}

\numberwithin{equation}{section}
\newtheorem{theorem}{Theorem}[section]
\newtheorem{proposition}[theorem]{Proposition}
\newtheorem{lemma}[theorem]{Lemma}
\newtheorem{corollary}[theorem]{Corollary}
\newtheorem*{nicolas}{Theorem N \textup{(Nicolas)}}
\newtheorem*{rosen}{Theorem R \textup{(Rosen)}}
\newtheorem*{landau}{Theorem L \textup{(Landau)}}
\theoremstyle{definition}
\newtheorem{definition}[theorem]{Definition}
\theoremstyle{remark}
\newtheorem{remark}[theorem]{Remark}

\newcommand{\RH}{\mathrm{RH}}
\newcommand{\GRH}{\mathrm{GRH}}
\DeclareMathOperator{\rad}{rad}
\DeclareMathOperator{\li}{li}
\DeclareMathOperator{\Tr}{Tr}
\newcommand{\sm}{\sideset{}{'}\sum}
\newcommand{\p}{\mathfrak p}
\newcommand{\Nm}{\mathrm N}
\newcommand{\OK}{\mathcal O_K}

\newcommand{\Jc}{\mathcal J}

\title[Primon gas dynamics and Riemann hypothesis]{Primon gas dynamics and Riemann hypothesis for all Number fields}
\author{Emre Alkan}
\address{Department of Mathematics, Ko\c{c} University, Rumelifeneri Yolu, 34450, Sar{\i}yer, \.{I}stanbul, T\"urkiye}
\email{ealkan@ku.edu.tr}
\date{}
\subjclass[2020]{82B10, 11M26, 11R42, 46L55}
\keywords{Riemann hypothesis, Dedekind zeta function, primon gas, partition of unity, Nicolas' criterion, Euler--Kronecker constant, Bost--Connes system}

\begin{document}

\begin{abstract}
A primon gas system for a number field $K$ is defined as the free bosonic system with one mode of energy $\log\Nm\p$ for every prime ideal $\p$ of $K$, where the partition function becomes the Dedekind zeta function $\zeta_K(\beta)$ which has its Hagedorn pole at $\beta=1$. Truncating the gas to the prime ideals having norm at most $x$ produces two quantities of interest: the analog $f_K(x)$ of Nicolas' function, built from the residue of $\zeta_K$ at its pole, and the free energy $\tau^K_\beta(x)$ of the discarded modes at the
inverse temperature $\beta>1$. Our main goal is to study the family of inequalities $\log f_K(x)<\tau^K_\beta(x)$ from a thermodynamical point of view. We find that for each $x$ they hold exactly for $\beta$ below a critical value $\beta^*_x$,
and then we are set to determine $\beta_c(K)=\liminf_x\beta^*_x$ in terms of the zeros of $\zeta_K$. If $\zeta_K$ has a vertical zero-free strip, then $\beta_c(K)=2-\Theta^\natural_K$, where
$\Theta_K^\natural$ is the supremum of the real parts of the non-real zeros, provided that these lie to the right of the real zeros; a real zero lying to the right of all non-real zeros
forces $\beta_c(K)=\infty$. As a leading application, we show that the Riemann hypothesis for a number field is equivalent to the universal threshold $\beta_c(K)\geq 3/2$. Under the Riemann hypothesis for $\zeta_K$, we prove an explicit formula for $\sqrt{x}\log x\log f_K(x)$ over the critical zeros of $\zeta_K$, and further show
that the behavior is governed by an explicit invariant of the shape $S_K=2+2\gamma_K+\log|d_K|-r_1(\gamma_{\mathbb Q}+\log4\pi)-2r_2(\gamma_{\mathbb Q}+\log2\pi)$ for $K$, where $\gamma_{\mathbb Q}$, $\gamma_K$, $d_K$, $(r_1,r_2)$ are the Euler-Mascheroni constant, the Euler--Kronecker constant, the discriminant, and the signature of $K$, respectively. For $K=\mathbb Q$, one
has $S_\mathbb Q<2$, which is the key mechanism behind the success of Nicolas' criterion. For $\mathbb Q(\sqrt{-163})$, the last imaginary quadratic field with class number 1, one has $S_K\approx7.75$, and numerically $f_K(x)>1$ is verified for every $9350\le x\le3\cdot10^7$. As notable consequences of this explicit formula, we show by assuming linear independence of zeros that Nicolas' inequality, $f_K(x)<1$, no longer holds when $x$ tends to infinity for all but finitely many imaginary quadratic fields and further find that the exact nature of $S_K$ severely limits the possible values of $\beta_c(K)$ to only $3/2$ and $\infty$. The approach we follow is heavily based on establishing an approximate partition of unity decomposition and its truncations involving Euler's function and primorial numbers.
\end{abstract}

\maketitle

\section{Introduction}\label{sec:intro}

\subsection{Construction of an arithmetic partition of unity}
The concept of a partition of unity is a major fruitful technique in analysis and topology that may arise under different guises leading to fundamentally important results. This usually takes the form of a decomposition $$1=h_1(x)+\cdots+h_n(x),$$
where $h_1,...,h_n$ are functions with common prescribed properties such as continuous or smooth, and their supports are also subject to some restrictions. The existence of such a decomposition is often very far 
from evident. Historically, it was first noticed by Urysohn that the existence of such decompositions characterizes normal Hausdorff spaces. This paved the way for the Tietze extension theorem and the Riesz representation theorem for locally compact Hausdorff spaces which is a vital tool for the construction of measures on topological groups (see \cite{Rud1} and Ch.~2 of \cite{Rud2}). The proof of Whitney's embedding theorem \cite{Whit} which shows that a compact finite dimensional manifold can be smoothly embedded in an Euclidean space of large enough dimension also rests on the construction of a suitable partition of unity. Discrete versions are often useful in algebra and arithmetic as well. To mention a few landmark developments, recall that if a finite group $G$ has $m$ conjugacy classes with representatives $x_1,\dots,x_m$, then
Burnside's lemma applied to the action of $G$ on itself by conjugation gives $$1=\sum_{i=1}^m\frac{1}{|C_G(x_i)|},$$ where $|C_G(x_i)|$ denotes the size of the centralizer of $x_i$, and Landau's theorem that only finitely many finite groups have exactly $m$
conjugacy classes directly follows from this identity. Identities of the form $$1=\sum_{n\in S}\frac{1}{n}$$ involving Egyptian fractions played a central role in Croot's celebrated solution of the Erd\H{o}s--Graham conjecture \cite{Cr}
and also in Zn\'am's problem \cite{BH}, \cite{CLZ} .

The starting point of this paper is a fundamental  identity
\begin{equation}\label{eq:PU0}
\sum_{\rad(\ell)=N_m}\frac{\varphi(N_m)}{\ell}=1,\qquad N_m=p_1p_2\cdots p_m,
\end{equation}
where $p_1=2<p_2=3<\cdots$ are the primes in ascending order, $\varphi$ is Euler's function and $\rad(\ell)$ is the product of the distinct primes dividing $\ell$. Identity \eqref{eq:PU0} is an immediate
consequence of the Euler product over the first $m$ primes, and it may be viewed as a partition of unity governed by Euler's function and primorial numbers. Its analogue for a number field $K$ reads
\begin{equation}\label{eq:PUK}
\sum_{\rad(\mathfrak a)=\mathfrak N}\frac{\varphi_K(\mathfrak N)}{\Nm\mathfrak a}=1,
\end{equation}
$$
\varphi_K(\mathfrak N)=|(\OK/\mathfrak N)^\times|=\Nm\mathfrak N\prod_{\p\mid\mathfrak N}\Bigl(1-\frac1{\Nm\p}\Bigr)
$$
for every squarefree ideal $\mathfrak N$ of the ring of integers $\OK$. Our first goal is to truncate \eqref{eq:PU0} and \eqref{eq:PUK} with the purpose of controlling the error. Our second and main task is then to relate the truncated objects to the location of the zeros of the Riemann and Dedekind zeta functions.

\subsection{Primon gas dynamics}
The primon gas, also called the Riemann gas \cite{Ju,Sp}, is defined as an idealized quantum system on the Hilbert space $\ell^2(\mathbb N)$ with orthonormal basis $(\varepsilon_n)$ and Hamiltonian
$$H\varepsilon_n=(\log n)\varepsilon_n.$$ By unique factorization, it is a free bosonic gas with one mode of energy $\log p$ for every prime $p$, and its partition function is given by the Riemann zeta function
$$
\Tr e^{-\beta H}=\zeta(\beta)=\sum_{n=1}^{\infty}\frac{1}{n^{\beta}}
$$
for $\beta>1$. The divergence of the partition function as $\beta\to1^+$ is simply the result of the simple pole of the Riemann zeta function 
$$
\zeta(\beta)\sim \frac{1}{\beta-1}.
$$
In physical terminology, this pole is named the Hagedorn singularity which represents a blow-up phenomenon in the thermal partition function or the free energy of dynamical systems such as a gas of hadrons or fundamental strings that occurs at a critical threshold known as the Hagedorn temperature. Above the Hagedorn temperature, hadronic matter is no longer stable, so it either evaporates or converts into quark matter. Therefore, this critical temperature is like a boiling point of hadronic matter. The existence of such a critical point was first proposed by Hagedorn \cite{Hage} in the course of understanding the thermodynamics of fireballs in high energy collisions whose existence was foreseen before by Fermi \cite{Fer}. Hagedorn based his discovery on a self-consistency principle concerning asymptotic agreement of the density of the states and the mass spectrum. Later, this critical temperature was shown to be related to a phase transition characterizing the deconfinement of quarks at high energies (see \cite{CP}). The same type of Hamiltonian appears in the
Bost--Connes system \cite{BC} with its standard representation, and such a system undergoes a phase transition with spontaneous symmetry breaking at $\beta=1$. At the center of these developments lies the idea of quantization, a governing technique which motivated the creation of important mathematical tools (see the seminal paper of Berezin \cite{Ber} in this respect). The construction and characterization of a self adjoint operator whose spectrum is the set of all positive integers was first achieved by Dirac \cite{Dir} who also laid the foundations of quantum field theory. The corresponding problem in the case when the spectrum is the set of all prime numbers turned out to be much more difficult and was finally solved by Bost and Connes \cite{BC} in a spectacular breakthrough formulated in the context of Hecke algebras. They constructed a quantum statistical model with a $C^*$-algebra of observables acted on by a one parameter group of automorphisms. Equilibrium states (Kubo-Martin-Schwinger KMS states) of such a system are described by the positive parameter $\beta$ representing an inverse temperature $T$ whose phases can be illustrated by the behavior of a ferromagnet. For a detailed study on the KMS and Gibbs states of spin lattice systems, the reader is advised to look at the work of Drago, Pettinari and van de Ven \cite{DPV}.
The consideration of this additional parameter $\beta$ is also at the heart of our approach as well, and the extra degree of freedom gained makes it possible for us to characterize the Riemann hypothesis in terms of quantum dynamical systems tuned with this parameter. These constructions naturally
extend to any number field $K$: the primon gas of $K$ lives on $\ell^2$-space of the set of nonzero ideals, its Hamiltonian is $$H\varepsilon_{\mathfrak a}=(\log\Nm\mathfrak a)\varepsilon_{\mathfrak a},$$
its partition function becomes the Dedekind zeta function
$$
\zeta_K(\beta)=\sum_{\mathfrak a\subseteq \OK}\frac{1}{(\Nm \mathfrak a)^{\beta}}, 
$$
for $\beta>1$, where $\mathfrak a$ ranges over all nonzero ideals of $\OK$,
and it matches with the Hamiltonian of Bost--Connes type systems over $K$ \cite{HP,LLN}. Adapting the perspective of $C^{*}$-dynamical systems, the finer theory of such systems has recently experienced a number of major advances in the literature, especially concerning the impact on arithmetic of number fields and representation theory. An important open problem raised by Bost and Connes in 1995 about the extremal properties of Bosonic systems was nicely settled by Yalkinoğlu \cite{Yal2}. A complete description of states for a number field with complex multiplication was given by Yalkinoğlu \cite{Yal1} and this was extended to all number fields by Laca,  Neshveyev and Trifkovi\'c \cite{LNT}. The behavior of partition functions as a dynamical invariant is extensively studied by Bruce, Laca and Takeishi \cite{BLT}. There are also far reaching connections to the theory of automorphic zeta functions as well. Indeed, Hartnoll and Yang \cite{HY} showed the amusing result that certain wave automorphic $L$-functions restricted to the positive real axis can act like the partition function of a gas of noninteracting charged oscillators labeled by primes, and this in turn gives the Witten index of a fermionic primon gas by an averaging method. If we keep only the modes attached to the prime ideals of the norm at most $x$, then the partition function becomes a finite truncated Euler product
$$Z^K_x(\beta)=\prod_{\Nm\p\le x}(1-\Nm\p^{-\beta})^{-1},$$ 
where the limiting behavior
$$
\lim_{x\rightarrow \infty}Z^K_x(\beta)=
\prod_{\p}(1-\Nm\p^{-\beta})^{-1}=\zeta_K(\beta)
$$
recovers the partition function through the complete Euler product over prime ideals. This truncated partition function is indeed finite for every $\beta>0$, and at the Hagedorn point it equals
$$Z^K_x(1)=\Nm\mathfrak N_x/\varphi_K(\mathfrak N_x),$$ where $\mathfrak N_x$ is the product of all prime ideals of norm at most $x$. For $K=\mathbb Q$ and $x=p_m$ this matches the quantity
$N_m/\varphi(N_m)$ of Nicolas' criterion (see \cite{Ni}). In Section~\ref{sec:gas}, we show that \eqref{eq:PUK} expresses the independence of the occupation numbers of the truncated gas, leading to a truncated harmonic sum over integers whose prime factors are among the first $m$ primes, with a partition function signifying an energy cutoff, and such that the resulting error in the approximate partition of unity corresponds to the probability of a large energy.

\subsection{Nicolas' criterion and its number field analog}
Nicolas \cite{Ni} proved that the Riemann hypothesis ($\RH$) holds if and only if $$N_m/\varphi(N_m)>e^\gamma\log\log N_m$$ holds for every $m$. The striking simplicity of the arithmetic condition makes this criterion very appealing. Equivalently, $\RH$ is valid if and only if $f(p_m)<1$ for every
$m$, where
\[
f(x)=e^\gamma\log\vartheta(x)\prod_{p\le x}\Bigl(1-\frac1p\Bigr),\qquad\vartheta(x)=\sum_{p\le x}\log p .
\]
Rosen \cite{Ro} extended Mertens' theorem to number fields: the product $$\prod_{\Nm\p\le x}(1-\Nm\p^{-1})^{-1}$$ is asymptotic to $e^\gamma\kappa_K\log x$, where $\kappa_K$ is the residue of $\zeta_K$
at $s=1$. This naturally prepares the way for us to formulate an analog of Nicolas' function,
\[
f_K(x)=e^\gamma\kappa_K\log\vartheta_K(x)\prod_{\Nm\p\le x}\Bigl(1-\frac1{\Nm\p}\Bigr),\qquad\vartheta_K(x)=\sum_{\Nm\p\le x}\log\Nm\p=\log\Nm\mathfrak N_x,
\]
which satisfies $f_K(x)\to1$ as $x\to\infty$. Note that $\kappa_K$ is precisely the residue of the partition function at its Hagedorn pole. Nicolas' inequality $f(x)<1$ compares the truncated partition function at $\beta=1$ with $e^\gamma\log\vartheta(x)$. We refine this comparison by introducing an additional parameter which will be the inverse temperature $\beta>1$.
For $\beta>1$ and $x\ge2$, we set
\[
\tau^K_\beta(x)=\log\zeta_K(\beta)-\log Z^K_x(\beta)=-\sum_{\Nm\p>x}\log\Bigl(1-\frac1{\Nm\p^{\beta}}\Bigr).
\]
This quantity is obviously positive. Moreover, it relates to the difference between the free energies of the truncated gas and of the full gas, and $$e^{-\tau^K_\beta(x)}$$ represents the probability that the full gas
at inverse temperature $\beta$ has no excitation in a mode of energy greater than $\log x$. The main object of study in this paper is the family of inequalities
\begin{equation}\label{eq:Cintro}
\log f_K(x)<\tau^K_\beta(x),
\end{equation}
which we denote by $C^K_\beta(x)$. For $K=\mathbb Q$ and $x=p_m$, a short calculation (see Section~\ref{sec:free}) shows that $C_\beta(p_m)$ is equivalent to the inequality
\[
\Phi_\beta(N_m)>\frac{e^\gamma}{\zeta(\beta)},
\]
where
$$
\qquad\Phi_\beta(N_m)=\frac{N_m}{\varphi(N_m)\log\log N_m}\prod_{p\le p_m}\Bigl(1-\frac1{p^\beta}\Bigr).
$$
Since $\tau^K_\beta(x)>0$, Nicolas' inequality $f_K(x)<1$ clearly implies that $C^K_\beta(x)$ holds for every $\beta>1$. Moreover, $\tau^K_\beta(x)$ is a strictly decreasing function of $\beta$ that tends to
$+\infty$ as $\beta\to1^+$ and to $0$ as $\beta\to\infty$ (see Lemma 4.3), the set of $\beta>1$ for which $C^K_\beta(x)$ is valid should form an interval $(1,\beta^*_x)$. We call $\beta^*_x\in(1,\infty]$ the critical inverse
temperature at level $x$, and set the threshold
\[
\beta_c(K)=\liminf_{x\to\infty}\beta^*_x .
\]
As we show in Proposition~\ref{prop:interval} below, $C^K_\beta(x)$ holds for all large $x$ when $\beta<\beta_c(K)$, and fails for infinitely many $x$ when $\beta>\beta_c(K)$.  Determining the exact nature of $\beta_c(K)$ as accurately as we can is the principal component of our motivation.

\subsection{Statement of main results}
We write $\Theta_K$ for the supremum of the real parts of all nontrivial zeros of $\zeta_K$, $\Theta_K^\natural$ for the supremum of the real parts of its non-real zeros (so that $\Theta_K^\natural\leq \Theta_K$), and
$\beta_K^\flat$ for the largest real zero of $\zeta_K$ in the interval $(\frac12,1)$, with the convention $\beta^\flat_K=\frac12$ if there is no such zero. When $\frac12\le\theta<1$, we denote by
$\RH_K(\theta)$ the statement $\Theta_K\le\theta$, and in particular $\GRH_K=\RH_K(\frac12)$. When $K=\mathbb Q$, we drop the index $K$; since $\zeta(\sigma)<0$ for $0<\sigma<1$, so that we have
$\Theta^\natural=\Theta$ and $\beta^\flat=\frac12$.
Our first contribution says that an upper bound for the real parts of the non-real zeros always imposes a lower bound for the critical temperatures of the corresponding system.

\begin{theorem}\label{thm:introA}
Let $\frac12\le\theta<1$ and assume that every non-real zero of $\zeta_K$ has real part at most $\theta$. Then for every $\varepsilon>0$, we have
$$\beta^*_x>2-\theta-(2+\varepsilon)\frac{\log\log x}{\log x}$$ for all sufficiently large $x$, and consequently $$\beta_c(K)\ge2-\theta.$$ Without any hypothesis, for every positive $\kappa$ less than the Vinogradov--Korobov constant $c_K$ in the prime ideal theorem for $K$,
$$\beta^*_x>1+\frac{\kappa}{(\log x)^{2/5}(\log\log x)^{1/5}}$$ holds for all sufficiently large $x$.
\end{theorem}
\noindent Our second result is a sort of converse and complements Theorem 1.1 by providing the reverse inequalities to identify the exact value of the threshold in terms of the location of the critical zeros.

\begin{theorem}\label{thm:introB}
Assume that $\Theta_K<1$ and that $\Theta_K^\natural>\max(\frac12,\beta^\flat_K)$. Then we have $$\beta_c(K)=2-\Theta_K^\natural.$$ In other words, $C^K_\beta(x)$ holds for all large $x$ when
$\beta<2-\Theta^\natural_K$, and fails for infinitely many $x$ when $\beta>2-\Theta^\natural_K$.
\end{theorem}

\noindent Note that it is not possible to eliminate the hypothesis $\Theta_K^\natural>\beta^\flat_K$ in Theorem 1.2. Our next result clearly demonstrates what could go wrong when real zeros dominate.

\begin{theorem}\label{thm:introC}
Assume that $\zeta_K$ has a real zero $\beta^\flat\in(\frac12,1)$ with $\beta^\flat>\Theta^\natural_K$. Then $f_K(x)<1$ for all sufficiently large $x$. Consequently, $\beta^*_x=\infty$ for all large
$x$ and $\beta_c(K)=\infty$, although $\GRH_K$ is false.
\end{theorem}

\noindent After Theorem 1.3, we can definitely say that
the family of inequalities $C_\beta^K(x)$ is powerful enough to detect only non-real zeros, but falls short of locating a real zero, such as a Siegel zero, lying to the right of all non-real zeros. The presence of such exceptional real zeros messes up the simplicity of the formulation in terms of the phases of the primon gas system. This is perhaps a tiny symptom hinting towards the nonexistence of such zeros whatsoever. Combining the above
theorems, we obtain the following elegant characterization of all quasi-Riemann hypotheses pertaining to all number fields whose zeta function has a vertical zero-free region and no real zeros between 1/2 and 1.

\begin{corollary}\label{cor:introD}
Assume that $\Theta_K<1$ and that $\zeta_K$ has no real zero in $(\frac12,1)$. Let $\frac12\le\theta<1$. Then $\RH_K(\theta)$ holds if and only if $C^K_\beta(x)$ holds for all large $x$ when
$1<\beta<2-\theta$, and this is the case if and only if $$\beta_c(K)\ge2-\theta.$$ In particular, $\GRH_K$ holds if and only if $\beta_c(K)\ge\frac32$.
\end{corollary}

\noindent By an amusing coincidence, based on the recent release of Open AI \cite{OpenAI} (see also another release by Cureton and Thorner \cite{CT}), we are allowed to take $\Theta_K\leq 11/12<1$ in Corollary 1.4 uniformly for all number fields. This monumental achievement, if fully verified to be true in the near future, would also eliminate the presence of real zeros very close to 1. But the hypothesis in Corollary 1.4 concerning the nonexistence of real zeros of $\zeta_K$ between $1/2$ and $1$ is not completely covered by these developments, since there could still be a real zero close to $1/2$ complicating our analysis. Therefore, we need to retain our hypothesis on the nonexistence of real zeros regardless of the presence of a vertical zero-free strip. This being said, the conclusion of Corollary 1.4 may still look a little bit paradoxical in the sense that, although different number fields could lead to different bosonic models, the Riemann hypothesis for any number field is universally tied to the same lower bound $3/2$ for the corresponding system. This criterion is notable in another sense and has the potential to provide strong evidence in favor of $\GRH_K$. If $\beta_c(K)$ is viewed as a random quantity in $[1,\infty]$ without any biases, then the chances that it will land in $[1,3/2)$ would be expected to be nil, and we could naively speculate on the grounds that the chances that $\GRH_K$ being true must be high. Corollary 1.4 also opens an attractive numerical window for the verification and falsification of $\GRH$. Any hypothetical measurement of $\beta_c(K)$ above or equal to $3/2$ would verify it. On the other hand, a measurement of $\beta_c(K)$ between $1$ and $3/2$ would falsify it and at the same time imply the truth of $$\RH_K(2-\beta_c(K)).$$ But of course, the relevant dynamical systems are idealized and there seems to be no grounds for conducting numerical experiments to determine the temperatures in a laboratory condition. As a final digression on the down side, note that when $\GRH_K$ holds, we would only get $$\beta_c(K)\ge\frac32,$$ and the question about the exact nature of $\beta_c(K)$, namely determining whether it is equal to $\frac32$ or larger, goes beyond the Riemann hypothesis. It turns out that an additional ingredient needed to tackle this problem can be formulated in terms of an explicit invariant associated with $K$ which severely limits the possible values of $\beta_c(K)$ to only $3/2$ and $\infty$ so that the distribution is indeed very biased, contrary to our naive interpretation above.

\begin{theorem}\label{thm:introE}
Assume for a number field $K$ that $\GRH_K$ holds. Then we have
\[
\sqrt x\log x\,\log f_K(x)=-2-\sum_\gamma\frac{x^{i\gamma}}{\frac14+\gamma^2}+O\Bigl(\frac1{\log x}\Bigr),
\]
where $\gamma$ runs over the ordinates of the nontrivial zeros of $\zeta_K$, counted with multiplicity. The sum of the coefficients is
\[
S_K=\sum_\gamma\frac1{\frac14+\gamma^2}=2+2\gamma_K+\log|d_K|-r_1(\gamma_{\mathbb Q}+\log4\pi)-2r_2(\gamma_{\mathbb Q}+\log2\pi),
\]
where $\gamma_{\mathbb Q}=0.5772...$ is the Euler-Mascheroni constant, $\gamma_K$ is the Euler--Kronecker constant of $K$, $d_K$ its discriminant and $(r_1,r_2)$ its signature. If $S_K<2$, then $f_K(x)<1$ for all large $x$, and therefore $\beta_c(K)=\infty$. If
$S_K>2$ and the distinct nonnegative ordinates of the zeros of $\zeta_K$ are linearly independent over $\mathbb Q$, then $f_K(x)>1$ for arbitrarily large $x$ and therefore $\beta_c(K)=\frac32$. Consequently, Nicolas' inequality fails for all but finitely many imaginary quadratic fields as the argument tends to infinity.
\end{theorem}

\noindent Let us remark that $S_K$ is an invariant of the Dedekind zeta function of $K$, hence also of $K$ up to isomorphism, since it will be shown below that it depends only on the zeros of $\zeta_K$. This precision is important since nonisomorphic fields can have the same zeta function, and such fields are called arithmetically equivalent (see especially \cite{Gass, Per1, Per2} for more on such subtle issues). The residue $\kappa_K$ is another classical invariant of $K$ that encodes a wealth of arithmetic and geometric information about the ring of integers through the class number formula 
$$
\kappa_K=\frac{2^{r_1}(2\pi)^{r_2}h_KR_K}{w_K\sqrt{|d_K|}},
$$
where $h_K$ is the class number, $R_K$ is the regulator and $w_K$ is the number of periodic, torsion elements belonging to the unit group $\OK^{\times}$.
In the case $K=\mathbb Q$, we have $$S_\mathbb Q=2+\gamma_{\mathbb Q}-\log4\pi=0.0461\ldots<2,$$ and Theorem~\ref{thm:introE} reproduces the mechanism underlying Nicolas' theorem: the number $2$ comes from the squares
of primes, and the inequality $S_\mathbb Q<2$ is what makes $f(x)<1$ under $\RH$. Nevertheless, for imaginary quadratic fields, we can generally justify that
$$S_K=\log(|d_K|/4\pi^2)+2+2\frac{L'}{L}(1,\chi_{d_K}),$$
which can be shown to tend to infinity with $|d_K|$ under $\GRH$. Hence, under $\GRH$ and linear independence, the literal analog of Nicolas' criterion,
namely ``$f_K(x)<1$ for all large $x$'', is doomed to fail for all but finitely many imaginary quadratic fields, and the correct analog is our threshold inequality $$\GRH_K\iff\beta_c(K)\ge\frac32$$ from
Corollary~\ref{cor:introD}. Table~\ref{tab:num} in Section~\ref{sec:GRH} confirms these predictions numerically for a sample of six chosen quadratic fields. In the above discussion, the curious transitional possibility $S_K=2$ is overlooked. This seems unlikely to happen for any number field $K$, but a proof of this escapes from us at present and is ultimately tied to the largely unknown arithmetic nature of $\gamma_K$.
As a final comment, note that our assumption on the linear independence of nonnegative ordinates alludes to the nonvanishing of $\zeta_K(1/2)$ since a set of real numbers containing zero would clearly be linearly dependent over the rationals. This nonvanishing was first conjectured by Chowla \cite{C1, C2} for all quadratic number fields. In particular, the central value for the Riemann zeta function is given by
$$
\zeta(1/2)=\frac{1}{1-\sqrt{2}}\sum_{n=1}^{\infty}
\frac{(-1)^{n-1}}{\sqrt{n}}=-1.4603...\ .
$$
The very first examples of number fields whose Dedekind zeta function vanishes at the central point were given by Armitage \cite{Arm}. Therefore, our assumption of linear independence of nonnegative ordinates in Theorem 1.5 can not hold for all number fields. However, statistically, we know that most of the quadratic number fields have nonvanishing central value. Under GRH, Özlük and Snyder \cite{OS} showed that this holds for at least $15/16$ of all quadratic discriminants. Then Soundararajan \cite{Sound}, in a groundbreaking development, obtained unconditionally that this ratio is at least $7/8$. Recently, Kandhil, Languasco and Moree \cite{KLM} proved on the basis of GRH and a certain conjecture about pair correlation of zeros that this ratio is actually 1. In particular, they gave the quantitative estimate
$$ 
\#\{\chi \pmod{q}\ : \ L(1/2,\chi)=0\}\ll
q^{1/2+\epsilon}
$$
for every small $\epsilon>0$. To conclude, our alluded assumption on the nonvanishing of $\zeta_K$ at the central point holds for the vast majority of number fields, and so is not very restrictive. The reader is further referred to \cite{Kand} about the vanishing of the derivative $\zeta_K'$ at $1/2$.

Lastly, for $K=\mathbb Q$, we develop the truncation of \eqref{eq:PU0} in detail. Let 
$$
\sm_{d\le n}\frac1d
$$
denote summation over the integers $d\le n$ all of whose prime factors are among $2,3,\dots,p_m$. We then show in Theorem~\ref{thm:APU} below that 
$$
\sm_{d\le n}\frac1d=\frac{N_m}{\varphi(N_m)}+E 
$$
with $E<0$, by obtaining explicit bounds for $|E|$ both for fixed $m$ and for $m$ of size
$c\log n/\log\log n$ with $0<c\le\frac12$. In Theorem~\ref{thm:Q} and Corollary~\ref{cor:sum}, we combine this with the results above and with Nicolas' theorem. It is to be obtained that $\RH$ holds if and only
if the inequality $$\Phi_{3/2}(N_m)>\frac{e^\gamma}{\zeta(3/2)}$$ is valid for all large $m$, and that this is also shown to be equivalent to the corresponding inequality for the truncated harmonic sums $\sum'_{d\le n}1/d$.

\subsection{Logical structure of the arguments}
The proofs are organized around one master identity and two key inequalities. For every level $x$, the inequality $C^K_\beta(x)$ is equivalent to $\beta<\beta^*_x$. Therefore, an upper bound for $\log f_K(x)$
gives a lower bound for $\beta^*_x$, and a lower bound for $\log f_K(x)$ at infinitely many $x$ gives an upper bound for $\beta_c(K)$. The tail $\tau^K_\beta(x)$ is of size
$x^{1-\beta}/((\beta-1)\log x)$ (see Lemma~\ref{lem:tail} below), so that the comparison reduces to the question of the size of $\log f_K(x)$ on the scale $x^{-b}$. The decisive identity in this respect happens to be the decomposition
\[
\log f_K(x)=J_K(x)+Q_K(x)+O(1/x)
\]
from Lemma~\ref{lem:decomp}. Here $J_K(x)$ is an integral of $\vartheta_K(t)-t$ against a positive kernel and is therefore linear in the error term of the prime ideal theorem, while $Q_K(x)$ is
a quadratic remainder that is always nonpositive. The upper bounds (Section~\ref{sec:upper}) make use of the explicit formula: a real zero contributes a negative term to $\vartheta_K(t)-t$, a non-real
zero $\rho$ contributes a term of size $t^{\operatorname{Re}\rho}$, and $Q_K\le0$. The lower bounds (Section~\ref{sec:lower}) use Landau's theorem on Mellin transform of functions with constant sign:
if $J_K(x)$ were eventually smaller than $x^{-b}$, then the Mellin transform of $x^{-b}-J_K(x)$ would be analytic up to its first real singularity, which is impossible when a non-real zero lies further to the right.
\subsection*{Notation}
To denote the iteration of natural logarithm, we prefer to use $\log_1x=\log x$ and $$\log_vx=\log(\log_{v-1}x)$$ for $v\ge2$. Given two positive functions $f$ and $g$, the notation $$f(x)\asymp g(x)$$ means that the quotient of these functions stays between two positive constants for all values of the argument under consideration. For a number field $K$ of degree $n_K=r_1+2r_2$ and discriminant $d_K$, the corresponding von Mangoldt function and Chebyshev function are defined by  
\[
\Lambda_K(\mathfrak a)=
\begin{cases}
\log\Nm\p & \text{if } \mathfrak{a} = \p^k \text{ with } k\ge1,\\
0 & \text{otherwise.}
\end{cases}
\]
\[
\psi_K(x)=\sum_{\Nm\mathfrak a\le x}\Lambda_K(\mathfrak a).
\ \ \ \ \ \ \ \ \ \ \ \ \ \ \ \ \ \ \ \ \ \ \ \ \ \
\]

\noindent Moreover, we let

\[
\pi_K(x)=\#\{\p:\Nm\p\le x\},
\]

\noindent be the prime ideal counting function and

\[
\li(x)=\int_2^x\frac{1}{\log t}\ dt
\]

\noindent be the logarithmic integral. The levels of $K$ are the distinct norms $q_1<q_2<\cdots$ of prime ideals; the functions $f_K$, $\vartheta_K$, $Z^K_x$ and $\tau^K_\beta$ are constant on each interval
$[q_j,q_{j+1})$, so the inequality $C^K_\beta(x)$ actually depends on the largest level not exceeding $x$. All implied constants may depend on $K$. We shall use the prime ideal theorem with the Vinogradov-Korobov type error term, in the form
\begin{equation}\label{eq:PIT}
\pi_K(x)=\li(x)+O\bigl(x\eta_K(x)\bigr),\qquad\vartheta_K(x)=x+O\bigl(x\eta_K(x)\bigr),\qquad\eta_K(x)=e^{-c_KL(x)},
\end{equation}
with some constant $c_K>0$ called the Vinogradov-Korobov constant in the prime ideal theorem for $K$, where
$$
L(x)=(\log x)^{3/5}(\log_2 x)^{-1/5}.
$$
When $K=\mathbb Q$, this is due to Vinogradov and Korobov \cite[Thm.~12.2]{Iv}, namely \eqref{eq:PIT} with $$\eta_\mathbb Q(x)=e^{-c_0L(x)}, \ {\text {\rm where}} \  c_0=c_{\mathbb Q} .$$
In the case of a general number field $K$, this follows from the Vinogradov-Korobov type zero-free region for $\zeta_K$ obtained by Sokolovski \cite{So} coupled with the corresponding prime ideal theorem of Mitsui \cite{Mi}, the weaker error term $e^{-c\sqrt{\log x}}$ of Landau \cite{La} would suffice for every purpose except the precise shape of the numerical window.
Finally, about the number of zeros whose ordinates are confined to $[T,T+1]$, we know that
$$
\#\{\rho=\beta+i\gamma\ : \ \zeta_K(\rho)=0, \ \
T\le|\gamma|\le T+1\}=O(\log(T+2)).
$$
There are only finitely many zeros in any bounded region, and the non-real zeros
satisfy $|\gamma|\ge\gamma_0$ for some constant $\gamma_0=\gamma_0(K)>0$.

\section{Truncated primon gases}\label{sec:gas}

Let $P$ be a finite set of prime ideals of $\OK$, $\mathcal I_P$ be the set of ideals all of whose prime factors belong to $P$, and let $\mathcal H_P=\ell^2(\mathcal I_P)$ the Hilbert space having orthonormal basis
$(\varepsilon_{\mathfrak a})_{\mathfrak a\in\mathcal I_P}$. We define the Hamiltonian $$H_P\varepsilon_{\mathfrak a}=(\log\Nm\mathfrak a)\varepsilon_{\mathfrak a}.$$ Every $\mathfrak a\in\mathcal I_P$
factors uniquely as a product of prime ideals $$\prod_{\p\in P}\p^{a_\p},$$ and the mapping $$\varepsilon_{\mathfrak a}\mapsto\bigotimes_{\p\in P}e_{a_\p}$$ becomes a unitary isomorphism of $\mathcal H_P$ onto
$\bigotimes_{\p\in P}\ell^2(\mathbb N_0)$. Under this isomorphism, we may write
\[
H_P=\sum_{\p\in P}(\log\Nm\p)\,\mathsf N_\p,\qquad\mathsf N_\p e_a=ae_a .
\]
Hence $H_P$ is the Hamiltonian of $|P|$ free bosonic modes, or equivalently of $|P|$ quantum harmonic oscillators with frequencies $\omega_\p=\log\Nm\p$ and with the zero point energy removed. The
subspace $\mathcal H_P$ of $\ell^2(\mathcal I_K)$ is invariant under the isometries $\mu_{\mathfrak b}\varepsilon_{\mathfrak a}=\varepsilon_{\mathfrak{ab}}$ with $\mathfrak b\in\mathcal I_P$, which generate the
semigroup part of the Bost--Connes type algebra of $K$ in its standard representation \cite{BC,LLN}. In this sense, the truncated gas acts as a subsystem of the Bost--Connes type system.

The partition function of the truncated gas is
\begin{equation}\label{eq:Zm}
Z_P(\beta)=\Tr e^{-\beta H_P}=\sum_{\mathfrak a\in\mathcal I_P}\frac1{\Nm\mathfrak a^\beta}=\prod_{\p\in P}\Bigl(1-\frac1{\Nm\p^\beta}\Bigr)^{-1},
\end{equation}
which converges for every $\beta>0$ because $P$ is finite; the product formula follows from unique factorization, each factor specifying a convergent geometric series. The Gibbs state at inverse
temperature $\beta$ is the probability measure given by 
$$\mathbb P_{\beta,P}(\{\mathfrak a\})=\Nm\mathfrak a^{-\beta}/Z_P(\beta)$$ on $\mathcal I_P$. Because the weight $\Nm\mathfrak a^{-\beta}$ is the product of the
weights $\Nm\p^{-a_\p\beta}$, the occupation numbers $\mathsf N_\p=v_\p(\mathfrak a)$ are independent under $\mathbb P_{\beta,P}$, and each of them is geometrically distributed with
$$\mathbb P_{\beta,P}(\mathsf N_\p\ge a)=\Nm\p^{-a\beta}.$$ The function $Z_P$ extends to a meromorphic function on $\mathbb C$ without zeros, whose poles are simple and lie on the imaginary axis at the points
$2\pi ik/\log\Nm\p$ with $k\in\mathbb Z$ and $\p\in P$. In particular, the truncated gas has no Hagedorn singularity on the positive real axis. The full gas has the partition function $\zeta_K(\beta)$ for
$\beta>1$, with $$\zeta_K(\beta)\sim\frac{\kappa_K}{\beta-1}$$ as $\beta\to1^+$, and the Gibbs measure becomes $$\mathbb P_\beta(\{\mathfrak a\})=\Nm\mathfrak a^{-\beta}/\zeta_K(\beta)$$ on the set $\mathcal I_K$ of all nonzero ideals.

\begin{proposition}\label{prop:dict}
Let $P$ be a finite set of prime ideals and $\mathfrak N=\prod_{\p\in P}\p$. Then $$Z_P(1)=\Nm\mathfrak N/\varphi_K(\mathfrak N).$$ The identity \eqref{eq:PUK} is equivalent to the statement that, under
$\mathbb P_{1,P}$, all modes are occupied with probability $1/\Nm\mathfrak N$. For every $n\ge1$,
\[
\sm_{\Nm\mathfrak d\le n}\frac1{\Nm\mathfrak d}:=\sum_{\substack{\mathfrak d\in\mathcal I_P\\ \Nm\mathfrak d\le n}}\frac1{\Nm\mathfrak d}=\Tr\bigl(e^{-H_P}\mathbf 1_{[0,\log n]}(H_P)\bigr)=Z_P(1)\,\mathbb P_{1,P}(H_P\le\log n),
\]
and the number of $\mathfrak d\in\mathcal I_P$ with $\Nm\mathfrak d\le y$ is the number of eigenvalues of $H_P$ in $[0,\log y]$. Finally, if $P$ consists of all prime ideals of norm at most $x$, then
$$\tau^K_\beta(x)=-\log\mathbb P_\beta(\mathcal I_P)$$ holds for every $\beta>1$.
\end{proposition}

\begin{proof}
The first formula is \eqref{eq:Zm} at $\beta=1$. By independence, the probability that every $\mathsf N_\p$ is at least $1$ equals $$\prod_{\p\in P}\Nm\p^{-1}=\frac{1}{\Nm\mathfrak N}.$$ On the other hand this
probability equals $$Z_P(1)^{-1}\sum_{\rad(\mathfrak a)=\mathfrak N}\Nm\mathfrak a^{-1},$$ since the ideals $\mathfrak a\in\mathcal I_P$ with all $\mathsf N_\p\ge1$ are exactly those with $\rad(\mathfrak a)=\mathfrak N$.
Using the relation $Z_P(1)=\Nm\mathfrak N/\varphi_K(\mathfrak N)$, the equality of the two expressions is precisely \eqref{eq:PUK}. The formula for the truncated sum and the statement about eigenvalues follow from
the fact that $H_P$ is diagonal in the basis $(\varepsilon_{\mathfrak a})$ with eigenvalues $\log\Nm\mathfrak a$. The last statement follows from $\mathbb P_\beta(\mathcal I_P)=Z_P(\beta)/\zeta_K(\beta)$.
\end{proof}

\section{The approximate partition of unity}\label{sec:APU}

\subsection{General number fields}
Truncating \eqref{eq:PUK} is equivalent to cutting the sum that defines $Z_P(1)$ in terms of energy. The resulting error comes from the contribution of large energies, and it can be estimated simply by counting the states.

\begin{proposition}\label{prop:APUK}
Let $P$ be a finite set of $M$ prime ideals, and define $\mathfrak N=\prod_{\p\in P}\p$, 
$$\Psi_P(y)=\#\{\mathfrak d\in\mathcal I_P:\Nm\mathfrak d\le y\}.$$ Then, for every $n\ge1$, 
\[
\sm_{\Nm\mathfrak d\le n}\frac1{\Nm\mathfrak d}=\frac{\Nm\mathfrak N}{\varphi_K(\mathfrak N)}+E,
\]
holds with
$$
-\int_n^\infty\frac{\Psi_P(y)}{y^2}\,dy\le E<0 .
$$
For fixed $P$, we have $$\Psi_P(y)=\frac{(\log y)^M}{M!\prod_{\p\in P}\log\Nm\p}+O\bigl((\log y)^{M-1}\bigr)$$ as $y\to\infty$, and therefore
$$|E|\le(1+o(1))\frac{(\log n)^M}{M!\,\prod_{\p\in P}\log\Nm\p}\cdot\frac1n$$ as $n\to\infty$. For all $P$ and $y\ge2$, we further have $$\Psi_P(y)\le\prod_{\p\in P}\bigl(1+\frac{\log y}{\log\Nm\p}\bigr).$$
\end{proposition}

\begin{proof}
By \eqref{eq:Zm} with $\beta=1$ the full sum over $\mathcal I_P$ equals $\Nm\mathfrak N/\varphi_K(\mathfrak N)$, so $-E$ is the sum of $\Nm\mathfrak d^{-1}$ over $\mathfrak d\in\mathcal I_P$ with $\Nm\mathfrak d>n$.
This sum is positive, hence $E<0$. Writing it as a Stieltjes integral and integrating by parts, we get
\[
-E=\int_n^\infty\frac{d\Psi_P(y)}{y}=-\frac{\Psi_P(n)}{n}+\int_n^\infty\frac{\Psi_P(y)}{y^2}\,dy\le\int_n^\infty\frac{\Psi_P(y)}{y^2}\,dy,
\]
where we used $\Psi_P(y)/y\to0$. The number $\Psi_P(y)$ is equal to the number of vectors $(a_\p)_{\p\in P}$ of nonnegative integers with $$\sum_\p a_\p\log\Nm\p\le\log y.$$ Thus, by the Lipschitz principle, it
equals the volume of the region $$\left\{(y_\p)\in\mathbb R^M_{\ge0}:\sum_\p y_\p\log\Nm\p\le\log y\right\}$$ up to an error $O((\log y)^{M-1})$ coming from the boundary. The change of variables
$x_\p=y_\p\log\Nm\p/\log y$ maps this region onto the standard simplex $$\left\{x_\p\ge0,\ \sum_\p x_\p\le1\right\}$$ with Jacobian $$(\log y)^M/\prod_\p\log\Nm\p.$$ The volume of the standard simplex in
dimension $M$ is $1/M!$: this is clear for $M=1$, and if it holds in dimension $M-1$, then integrating over the last coordinate gives $$\int_0^1(1-t)^{M-1}/(M-1)!\,dt=1/M!.$$ This proves the asymptotic
formula for $\Psi_P$, and since $$\int_n^\infty(\log y)^My^{-2}dy\sim(\log n)^M/n,$$ it also proves the bound for $|E|$ as well. The uniform bound is immediate from the observation that each $a_\p$ lies between $0$ and
$\log y/\log\Nm\p$.
\end{proof}
\noindent In the language of Section~\ref{sec:gas}, we can say that $$-E/Z_P(1)=\mathbb P_{1,P}(H_P>\log n)$$ is the probability that the truncated gas at the Hagedorn point has energy larger than $\log n$, and the asymptotic
formula for $\Psi_P$ matches with the Weyl law $$E^M/(M!\prod_\p\omega_\p)$$ for $M$ oscillators of frequencies $\omega_\p$, that is, the classical phase space volume below energy $E=\log y$.

\subsection{The rational case}
For $K=\mathbb Q$ and $P=\{p_1,\dots,p_m\}$, there is an elementary derivation of the same identity through a partition of the set $\mathbb N_n=\{1,\dots,n\}$, which shows how \eqref{eq:PU0}
could arise from simple counting. For nonnegative integers $k_1,\dots,k_m$ with $2^{k_1}\cdots p_m^{k_m}\le n$ let
\[
R_{k_1,\dots,k_m}=\{2^{k_1}\cdots p_m^{k_m}\,r\le n:\ (r,N_m)=1\}
\]
be the set of elements of $\mathbb N_n$ that are exactly divisible by $2^{k_1}\cdots p_m^{k_m}$. Every element of $\mathbb N_n$ lies in exactly one of these sets, so they form a partition of $\mathbb N_n$. The
cardinality of $R_{k_1,\dots,k_m}$ is the number of integers $r\le n/2^{k_1}\cdots p_m^{k_m}$ coprime to $N_m$. Each such $r$ lies in a reduced residue class modulo $N_m$, and we may write uniquely
$r=N_mt-h$ with $t\ge1$ and $1\le h\le N_m$, $(h,N_m)=1$. The condition $r\le n/2^{k_1}\cdots p_m^{k_m}$ is then equivalent to
\[
1\le t\le\frac{n}{2^{k_1+1}\cdots p_m^{k_m+1}}+\frac h{N_m},
\]
so that the class of $-h$ contributes exactly $$\bigl[\frac{n}{2^{k_1+1}\cdots p_m^{k_m+1}}+\frac h{N_m}\bigr]$$ many elements to $R_{k_1,\dots,k_m}$. Summing over the partition, we obtain
\begin{equation}\label{eq:count}
n=\sum_{\substack{2^{k_1}\cdots p_m^{k_m}\le n\\ 1\le h\le N_m,\ (h,N_m)=1}}\Bigl[\frac{n}{2^{k_1+1}\cdots p_m^{k_m+1}}+\frac h{N_m}\Bigr]
\end{equation}
$$
\ \ \ \ \ \ \ \ \ \ \ \ \
=\sum_{\substack{2^{k_1}\cdots p_m^{k_m}\le n\\ 1\le h\le N_m,\ (h,N_m)=1}}\Bigl(\frac{n}{2^{k_1+1}\cdots p_m^{k_m+1}}+\frac h{N_m}\Bigr)-E_{n,m},
$$
where $E_{n,m}$ is the sum of the fractional parts, and by trivial estimate we have $$0\le E_{n,m}\le\varphi(N_m)\cdot\#\{2^{k_1}\cdots p_m^{k_m}\le n\}.$$ For $m\ge2$ the reduced residues are symmetric about $N_m/2$, and consequently
$$\sum h=N_m\varphi(N_m)/2.$$ Using this and then dividing \eqref{eq:count} by $n$, we obtain
\begin{equation}\label{eq:E1}
1=\sum_{2^{k_1}\cdots p_m^{k_m}\le n}\frac{\varphi(N_m)}{2^{k_1+1}\cdots p_m^{k_m+1}}+E_1,\qquad E_1=\frac1n\Bigl(\frac{\varphi(N_m)}{2}\#\{2^{k_1}\cdots p_m^{k_m}\le n\}-E_{n,m}\Bigr).
\end{equation}
Both terms in brackets lie between $0$ and $\varphi(N_m)\#\{2^{k_1}\cdots p_m^{k_m}\le n\}$, and it follows that $$|E_1|\le\frac{\varphi(N_m)}n\#\{2^{k_1}\cdots p_m^{k_m}\le n\}.$$ Now put
$\ell=2^{k_1+1}\cdots p_m^{k_m+1}$; then $\rad(\ell)=N_m$, and conversely every $\ell$ with $\rad(\ell)=N_m$ is of this form. Put further $d=\ell/N_m=2^{k_1}\cdots p_m^{k_m}$ and
$E=-\frac{N_m}{\varphi(N_m)}E_1$. Then \eqref{eq:E1} takes the two equivalent forms
\begin{equation}\label{eq:APU}
1=\sum_{\substack{\ell\le nN_m\\ \rad(\ell)=N_m}}\frac{\varphi(N_m)}\ell+E_1,\qquad
\sm_{d\le n}\frac1d=\frac{N_m}{\varphi(N_m)}+E
\end{equation}
with
$$
|E|\le\frac{N_m}{n}\,\#\{2^{k_1}\cdots p_m^{k_m}\le n\}.
$$
The first form is the truncated partition of unity, with the number $1$ on the left-hand side and an explicitly controlled error. By Proposition~\ref{prop:APUK} we know in addition that $E<0$,
and by Proposition~\ref{prop:dict} that $E_1=\mathbb P_{1,P}(H_P>\log n)$ lies in $(0,1)$. A lower bound of a different kind can be obtained without an error term once $n$ is large compared to $N_m$.

\begin{proposition}\label{prop:lower}
If $a\ge1$ is an integer and $n\ge N_m^a$, then 
$$
\sm_{d\le n}\frac1d>
\zeta(a+1)^{-1}\frac{N_m}{\varphi(N_m)}.
$$
\end{proposition}

\begin{proof}
Every $d=2^{a_1}\cdots p_m^{a_m}$ with $a_i\le a$ for all $i$ satisfies $d\le N_m^a\le n$, and therefore the sum is at least
$$\prod_{p\le p_m}(1+p^{-1}+\cdots+p^{-a})=\prod_{p\le p_m}(1-p^{-a-1})(1-p^{-1})^{-1}.$$ Since $$\prod_{p\le p_m}(1-p^{-a-1})>\prod_p(1-p^{-a-1})=1/\zeta(a+1),$$ the claim follows.
\end{proof}

To estimate $E$ in the regime where $m$ grows with $n$, we need to control the sizes of $N_m$, $m!$ and the relevant product $$\prod_{p\le p_m}\log p.$$ Cipolla's expansion of the $m$-th prime \cite{Ci} gives
$$p_m=m\log m+m\log_2m-m+O(m\log_2m/\log m).$$ The prime number theorem gives $$\vartheta(p_m)=p_m+O(p_m\eta_\mathbb Q(p_m)),$$ and the error term here can be absorbed into $O(m\log_2m/\log m)$. Partial summation then gives
$$
\sum_{p\le x}\log_2p=\pi(x)\log_2x-\int_2^x\frac{\pi(t)}{t\log t}dt=\pi(x)\log_2x+O(x/(\log x)^2),
$$
and $\log_2p_m=\log_2m+O(\log_2m/\log m)$. Together with Stirling's formula $$m!=\exp\left({m\log m-m+O(\log m)}\right),$$ these yield the precise asymptotic representations,
\begin{equation}\label{eq:Nm}
\begin{gathered}
N_m=\exp\left({m\log m+m\log_2m-m+O(\frac{m\log_2m}{\log m})}\right),\\
\prod_{p\le p_m}\log p=\exp\left({m\log_2m+O(\frac{m\log_2m}{\log m})}\right),
\ \ \ \ \ \ \ \ \ \ \ \ \ \ \ \ \ 
\end{gathered}
\end{equation}
where the notation $\exp(.)$ refers to the exponential function of its argument.
\begin{theorem}[Approximate partition of unity]\label{thm:APU}
For all $n,m\ge1$ we have 
$$
\sm_{d\le n}\frac1d=\frac{N_m}{\varphi(N_m)}+E
$$
with $E<0$. There is an absolute constant $B>0$ such that for every large enough but fixed $m$ we have, as $n\to\infty$,
\[
|E|\le\frac{(\log n)^m}{n}\exp\Bigl(\frac{Bm\log_2m}{\log m}\Bigr).
\]
If $m=\frac{c\log n}{\log_2n}+O(1)$ with $0<c\le\frac12$, then as $n\to\infty$
\[
|E|\le\frac{1}{n^{1-2c}\exp\Bigl(\frac{c\log n\log_3n}{\log_2n}+\bigl(c-c\log c+o(1)\bigr)\frac{\log n}{\log_2n}\Bigr)},
\]
and in particular $E\to0$.
\end{theorem}

\begin{proof}
For fixed $m$, \eqref{eq:APU} and the asymptotic formula of Proposition~\ref{prop:APUK} give $$|E|\le(1+o(1))\frac{N_m(\log n)^m}{m!n\prod_{i\le m}\log p_i}.$$ By \eqref{eq:Nm} and Stirling's formula, the terms $m\log m$,
$m\log_2m$ and $-m$ cancel in the exponent of the quantity to give $$\frac{N_m}{m!\prod_{i\le m}\log p_i}=\exp(O(m\log_2m/\log m)).$$ 
Enlarging the constant to absorb the factor $1+o(1)$ gives the first bound. In the second regime, the asymptotic formula for the number of smooth numbers is not uniform enough, and we use the uniform bound of Proposition~\ref{prop:APUK} instead:
\[
\#\{2^{k_1}\cdots p_m^{k_m}\le n\}\le\prod_{p\le p_m}\Bigl(1+\frac{\log n}{\log p}\Bigr)=\frac{(\log n)^m}{\prod_{p\le p_m}\log p}\prod_{p\le p_m}\Bigl(1+\frac{\log p}{\log n}\Bigr).
\]
Since $1+u\le e^u$, the last product is at most $\exp(\vartheta(p_m)/\log n)$. Because $$\vartheta(p_m)\sim m\log m\sim c\log n,$$ this factor is $e^{(1+o(1))c}$, which is absorbed in the error term
$o(\log n/\log_2n)$ below. By \eqref{eq:APU} and \eqref{eq:Nm}, it is clear that
\[
|E|\le\frac{N_m(\log n)^m}{n\prod_{p\le p_m}\log p}\,e^{O(1)}=\frac1n\exp\Bigl(m\log m-m+m\log_2n+O\Bigl(\frac{m\log_2m}{\log m}\Bigr)\Bigr).
\]
Now we have $$m\log_2n=c\log n+O(\log_2n),$$ $$m=\frac{c\log n}{\log_2n}+O(1),$$ $$\log m=\log_2n-\log_3n+\log c+o(1),$$ and therefore $$\frac{m\log_2m}{\log m}=o\left(\frac{\log n}{\log_2n}\right).$$ Combining these, it follows that
\[
m\log m-m+m\log_2n=2c\log n-\frac{c\log n\log_3n}{\log_2n}+(c\log c-c)\frac{\log n}{\log_2n}+o\Bigl(\frac{\log n}{\log_2n}\Bigr),
\]
which is the stated bound. When $c\le\frac12$ the factor $n^{2c-1}$ is at most $1$, while $$\frac{c\log n\log_3n}{\log_2n}\to\infty;$$ hence in particular, $E\to0$ in this regime as well.
\end{proof}

\begin{remark}
For fixed $m$, partial summation in Proposition~\ref{prop:APUK} shows that the true size of $|E|$ is about
$$\frac{(1+o(1))(\log n)^{m-1}}{(m-1)!n\prod_{i\le m}\log p_i},$$ 
which is smaller than the bound of
Theorem~\ref{thm:APU} by a factor of order $m/\log n$. For $c>\frac12$, the method does not show that $E\to0$, and the question of how fast $m$ may grow with $n$ while $E\to0$ remains a delicate open problem.
\end{remark}

\section{Nicolas functions, free energies and critical temperatures}\label{sec:free}

\begin{rosen}[\cite{Ro}]
As $x\to\infty$, $$\prod_{\Nm\p\le x}(1-\Nm\p^{-1})^{-1}\sim e^\gamma\kappa_K\log x,$$ where $\kappa_K$ is the residue of $\zeta_K$ at $s=1$.
\end{rosen}
\noindent By Theorem~R and $\vartheta_K(x)\sim x$, the function $$f_K(x)=e^\gamma\kappa_K\log\vartheta_K(x)\prod_{\Nm\p\le x}(1-\Nm\p^{-1})$$ tends to $1$. In the case where $K=\mathbb Q$, this is Nicolas' function $f$, and
$$f(p_m)=e^\gamma\varphi(N_m)\log_2N_m/N_m$$ because $\log N_m=\vartheta(p_m)$. Our intention is now to prove a key identity on which all future estimates rest. Let us begin by setting
\[
r_K(t)=\vartheta_K(t)-t,\qquad\varepsilon_K(t)=\frac{r_K(t)}t,\qquad k(t)=\frac{1+\log t}{t^2(\log t)^2},\qquad J_K(x)=\int_x^\infty r_K(t)k(t)\,dt .
\]
The integral converges absolutely by \eqref{eq:PIT}, and the fact that $k(t)>0$ for $t>1$.

\begin{lemma}[Main Decomposition]\label{lem:decomp}
There is a nonpositive function $Q_K$ such that, as $x\to\infty$,
\[
\log f_K(x)=J_K(x)+Q_K(x)+O\Bigl(\frac1x\Bigr)
\]
holds with
$$
Q_K(x)=O\Bigl(\frac{\varepsilon_K(x)^2}{\log x}\Bigr).
\ \ \ \ \ \ \ \ \ \ \ 
$$
\end{lemma}

\begin{proof}
Every prime ideal has norm at least $2$, so partial summation gives
\[
\sum_{\Nm\p\le x}\frac1{\Nm\p}=\int_{2^-}^x\frac{d\vartheta_K(t)}{t\log t}=\frac{\vartheta_K(x)}{x\log x}+\int_2^x\vartheta_K(t)k(t)\,dt .
\]
We insert $\vartheta_K(t)=t+r_K(t)$. A direct computation shows that $$\int_2^xtk(t)dt=\log_2x-\frac1{\log x}-\log_22+\frac1{\log2}$$ and 
$$
\int_2^x r_Kk\,dt=\int_2^\infty r_Kk\,dt-J_K(x).
\ \ \ \ \ \ \ \ \ \ 
$$ 
Since
$$\frac{\vartheta_K(x)}{x\log x}=\frac1{\log x}+\frac{\varepsilon_K(x)}{\log x},$$ the terms $\pm\frac1{\log x}$ cancel, and we obtain
\[
\sum_{\Nm\p\le x}\frac1{\Nm\p}=\log_2x+B_K+\frac{\varepsilon_K(x)}{\log x}-J_K(x)
\]
with a constant $B_K$. Next, we pass from $\sum1/\Nm\p$ to $-\sum\log(1-1/\Nm\p)$. To this end, note that for $0<u\le\frac12$, we have $$0\le-\log(1-u)-u\le u^2/(1-u)\le2u^2.$$ At most $n_K$ prime ideals have a given norm,
so that $$\sum_{\Nm\p>x}\{-\log(1-\Nm\p^{-1})-\Nm\p^{-1}\}\le2n_K\sum_{n>x}n^{-2}=O(1/x)$$
holds. Consequently, we may write
\[
-\sum_{\Nm\p\le x}\log\Bigl(1-\frac1{\Nm\p}\Bigr)=\log_2x+A_K+\frac{\varepsilon_K(x)}{\log x}-J_K(x)+O\Bigl(\frac1x\Bigr)
\]
with another constant $A_K$. As $x\to\infty$, the terms $\varepsilon_K(x)/\log x$, $J_K(x)$ and $O(1/x)$ all tend to zero, and therefore Theorem~R forces $$A_K=\gamma+\log\kappa_K.$$ Taking logarithms in the definition of
$f_K$, and then inserting this expansion, we find
\[
\log f_K(x)=\log\log\vartheta_K(x)-\log_2x-\frac{\varepsilon_K(x)}{\log x}+J_K(x)+O\Bigl(\frac1x\Bigr).
\]
Using $\log\vartheta_K(x)=\log x+\log(1+\varepsilon_K(x))$, we have $$\log\log\vartheta_K(x)-\log_2x=\log\Bigl(1+\frac{\log(1+\varepsilon_K(x))}{\log x}\Bigr).$$ 
This suggests us to define the quantity
\[
Q_K(x)=\log\Bigl(1+\frac{\log(1+\varepsilon_K(x))}{\log x}\Bigr)-\frac{\varepsilon_K(x)}{\log x}.
\]
Then the previous display is the claimed identity. The inequality $\log(1+v)\le v$, valid for $v>-1$, applied first to the outer logarithm, and then to $\log(1+\varepsilon_K)$, immediately gives
$$Q_K(x)\le\frac{\log(1+\varepsilon_K(x))}{\log x}-\frac{\varepsilon_K(x)}{\log x}\le0.$$ 
In particular, $Q_K(x)$ is nonpositive. Lastly, since $\varepsilon_K(x)\to0$, the expansions $\log(1+v)=v+O(v^2)$ give
$Q_K(x)=O(\varepsilon_K(x)^2/\log x)$ as desired.
\end{proof}

\begin{remark}
In the above proof, the terms $\pm\varepsilon_K(x)/\log x$ cancel exactly. This cancellation is the exact reason why Nicolas' normalization by $\log\vartheta(x)=\log_2N_m$, rather than by $\log x$, is the natural one: it
removes the first order dependence on the pointwise value of $\vartheta_K(x)-x$ and leaves the averaged quantity $J_K(x)$. The remaining nonlinear term $Q_K$ is of second order and has a variable sign.
\end{remark}

We may now turn our full attention to the inequalities $C_\beta^K(x)$ and justify the well-definedness of $\beta_c(K)$. When $K=\mathbb Q$, we first verify the equivalence stated in the introduction. Since $$\zeta(\beta)^{-1}=\prod_{p\le p_m}(1-p^{-\beta})\cdot e^{-\tau_\beta(p_m)},$$
the inequality $\Phi_\beta(N_m)>e^\gamma/\zeta(\beta)$ is equivalent to $$\frac{N_m}{\varphi(N_m)\log_2N_m}>e^\gamma e^{-\tau_\beta(p_m)},$$ that is, to $f(p_m)^{-1}>e^{-\tau_\beta(p_m)}$, which is $C_\beta(p_m)$. In
Nicolas' notation, with $$g(x)=f(x)\prod_{p>x}(1-p^{-\beta})^{-1},$$ this is the inequality $g(p_m)<1$. Let us also record the useful form
\begin{equation}\label{eq:Cbeta}
C_\beta(p_m)\iff\frac{N_m}{\varphi(N_m)}>e^\gamma\log_2N_m\prod_{p>p_m}\Bigl(1-\frac1{p^\beta}\Bigr),
\end{equation}
which shows that $C_\beta(p_m)$ is a weakening of Nicolas' inequality by the factor $\prod_{p>p_m}(1-p^{-\beta})<1$, and that this factor tends to $1$ as $\beta\to\infty$.

\begin{lemma}\label{lem:mono}
For a fixed $x\ge2$ the function $\beta\mapsto\tau^K_\beta(x)$ is continuous and strictly decreasing on $(1,\infty)$. It tends to $+\infty$ as $\beta\to1^+$ and to $0$ as $\beta\to\infty$.
\end{lemma}

\begin{proof}
We have $$\tau^K_\beta(x)=\sum_{\Nm\p>x}\sum_{k\ge1}k^{-1}\Nm\p^{-k\beta}.$$ Each term is positive, continuous and strictly decreasing in $\beta$, and the series converges uniformly on $[\beta_0,\infty)$ for every
$\beta_0>1$; this gives continuity and strict monotonicity. Obviously, $$\tau^K_\beta(x)\ge\sum_{\Nm\p>x}\Nm\p^{-\beta}.$$ Moreover, we know that $$\sum_{\Nm\p>x}\Nm\p^{-1}=\infty$$ by Theorem~R. Monotone convergence now shows that
$\tau^K_\beta(x)\to\infty$ as $\beta\to1^+$. Finally, $$\tau^K_\beta(x)\le n_K\sum_{n>x}n^{-\beta}(1-n^{-\beta})^{-1},$$ and the righthand side tend to $0$ as $\beta\to\infty$.
\end{proof}
\noindent Armed with Lemma 4.3, we are in perfect position to officially give and justify at the same time the definition of $\beta_c(K)$ alluded before.
\begin{definition}
Let $x\ge2$. If $f_K(x)\le1$, then we put $\beta^*_x=\infty$. If $f_K(x)>1$, then by Lemma~\ref{lem:mono}, there is a unique $\beta^*_x\in(1,\infty)$ with $\tau^K_{\beta^*_x}(x)=\log f_K(x)$. We call $\beta^*_x$
the critical inverse temperature at level $x$, and we are allowed to put $$\beta_c(K)=\liminf_{x\to\infty}\beta^*_x,$$ the limit inferior being taken over the levels of $K$. We prefer to write $C^K_\beta$ for the statement that
$C^K_\beta(x)$ holds for all sufficiently large $x$.
\end{definition}

\begin{proposition}\label{prop:interval}
For every $x\ge2$ the set of $\beta>1$ for which $C^K_\beta(x)$ holds is the interval $(1,\beta^*_x)$; in particular $\beta^*_x=\infty$ if and only if $f_K(x)\le1$. If $1<\beta<\beta_c(K)$, then
$C^K_\beta$ holds. If $\beta>\beta_c(K)$, then $C_\beta^K(x)$ fails for infinitely many levels $x$. Consequently $\beta_c(K)$ is the supremum of those $\beta_1>1$ such that $C^K_\beta$ holds for every
$\beta\in(1,\beta_1)$.
\end{proposition}

\begin{proof}
If $f_K(x)\le1$, then $\log f_K(x)\le0<\tau^K_\beta(x)$ for every $\beta>1$, so $C^K_\beta(x)$ holds for all $\beta>1$. If $f_K(x)>1$, then by Lemma~\ref{lem:mono}, inequality
$\tau^K_\beta(x)>\log f_K(x)$ holds exactly when $\beta<\beta^*_x$. This proves the first assertion. If $\beta<\beta_c(K)$, the definition of the limit inferior gives $\beta^*_x>\beta$ for all large levels
$x$, and by the first assertion $C^K_\beta(x)$ holds for those $x$. If $\beta>\beta_c(K)$, then $\beta^*_x<\beta$ for infinitely many levels $x$, and for each of them $\beta\notin(1,\beta^*_x)$, so
$C^K_\beta(x)$ fails. The last assertion is a reformulation of the two preceding ones.
\end{proof}

\noindent Let us now turn our attention to providing a useful estimation for the size of $\tau^K_\beta(x)$ as given by the following lemma.

\begin{lemma}[Tails]\label{lem:tail}
Uniformly for $\beta$ in any compact subset of $(1,\infty)$ we have, as $x\to\infty$,
\[
\tau^K_\beta(x)=\frac{1+O(1/\log x)}{(\beta-1)x^{\beta-1}\log x}.
\]
Moreover, uniformly for $0<\delta\le1$ with $\delta\log x\ge1$,
\[
\tau^K_{1+\delta}(x)\ge\bigl(1+O((\log x)^2\eta_K(x))\bigr)E_1(\delta\log x),
\]
where
$$
E_1(y)=\int_y^\infty\frac{e^{-u}}u\,du.
$$
\end{lemma}

\begin{proof}
Let us start by splitting $$\tau^K_\beta(x)=\sum_{\Nm\p>x}\Nm\p^{-\beta}+\sum_{\Nm\p>x}\sum_{k\ge2}k^{-1}\Nm\p^{-k\beta}.$$ The second sum is at most $$\sum_{\Nm\p>x}\Nm\p^{-\beta}(\Nm\p^\beta-1)^{-1}\le2n_K\sum_{n>x}n^{-2\beta}=O(x^{1-2\beta}),$$
which is negligible. To analyze the first sum, we write $\pi_K(t)=\li(t)+R(t)$. Partial summation then gives
\[
\sum_{\Nm\p>x}\frac1{\Nm\p^\beta}=-\frac{\pi_K(x)}{x^\beta}+\beta\int_x^\infty\frac{\pi_K(t)}{t^{\beta+1}}dt.
\]
Using $$\int_x^\infty\li(t)t^{-\beta-1}dt=\frac{\li(x)}{\beta x^\beta}+\frac1\beta\int_x^\infty\frac{dt}{t^\beta\log t},$$ we obtain
\[
\sum_{\Nm\p>x}\frac1{\Nm\p^\beta}=\int_x^\infty\frac{dt}{t^\beta\log t}-\frac{R(x)}{x^\beta}+\beta\int_x^\infty\frac{R(t)}{t^{\beta+1}}dt .
\]
By \eqref{eq:PIT}, the last two terms are $$O(x^{1-\beta}\eta_K(x))+O(\beta\eta_K(x)x^{1-\beta}/(\beta-1)),$$ where we used the fact that $\eta_K$ is decreasing. For the first integral, integration by parts gives
$$\int_x^\infty\frac{dt}{t^\beta\log t}=\frac{1}{(\beta-1)x^{\beta-1}\log x}-\frac1{\beta-1}\int_x^\infty\frac{dt}{t^\beta(\log t)^2}$$ and the last integral is at most $$\frac{1}{(\beta-1)x^{\beta-1}(\log x)^2};$$ all
constants are uniform with respect to $\beta$ in a compact set. This proves the first statement. For the second statement, note that all terms of $\tau^K_\beta$ are positive, and therefore $$\tau^K_{1+\delta}(x)\ge\sum_{\Nm\p>x}\Nm\p^{-1-\delta}$$ holds. From the substitution
$u=\delta\log t$, it is readily seen that $$\int_x^\infty\frac{dt}{t^{1+\delta}\log t}=E_1(\delta\log x).$$ The error terms become $$O(\eta_K(x)x^{-\delta}(1+\delta^{-1})).$$ Using the classical inequality, $$E_1(y)>\frac{e^{-y}}{y+1}$$ from 
\cite[\S5.1]{AS}, their ratio to $E_1(\delta\log x)$ is $$O(\eta_K(x)(1+\delta^{-1})(\delta\log x+1)),$$ and for $(\log x)^{-1}\le\delta\le1$, it becomes $O((\log x)^2\eta_K(x))$. This completes the proof.
\end{proof}

\section{Upper bounds for $\log f_K$ and lower bounds for the critical temperatures}\label{sec:upper}

We will use the truncated explicit formula of Lagarias and Odlyzko \cite{LO}: for $x\ge2$ and $T\ge2$,
\begin{equation}\label{eq:explicit}
\psi_K(x)=x-\sum_{|\gamma|<T}\frac{x^\rho}\rho+O\Bigl(\frac xT(\log xT)^2+\log x\Bigr),
\end{equation}
where $\rho=\beta+i\gamma$ runs over the nontrivial zeros of $\zeta_K$ counted with multiplicity. For $K=\mathbb Q$, this can be found in \cite[Ch.~17]{Dav}.

\begin{lemma}\label{lem:onesided}
Let $\frac12\le\theta<1$ and assume that every non-real zero of $\zeta_K$ has real part at most $\theta$. Then there are constants $C,C'>0$ such that $$r_K(t)\le Ct^\theta(\log t)^2$$ for $t\ge2$ and
$$\log f_K(x)\le C'x^{\theta-1}\log x$$ for large $x$. If $\RH_K(\theta)$ holds, then also $$|r_K(t)|\le Ct^\theta(\log t)^2$$ and $$|\log f_K(x)|\le C'x^{\theta-1}\log x.$$ Without any hypothesis, there is a constant $C''>0$ such that
$$\log f_K(x)\le C''\eta_K(x)$$ holds for large $x$, and for $K=\mathbb Q$ this holds with the Vinogradov--Korobov function $\eta_\mathbb Q(x)$.
\end{lemma}

\begin{proof}
Apply \eqref{eq:explicit} with $T=t$. A real zero $\rho=\beta\in(0,1)$ contributes $-t^\beta/\beta$, which is negative. A non-real zero contributes at most $t^\theta/|\gamma|$ in absolute value, because
$|t^\rho|=t^{\operatorname{Re}\rho}\le t^\theta$ and $|\rho|\ge|\gamma|$. Since the non-real zeros satisfy $|\gamma|\ge\gamma_0$ and there are $O(\log(T+2))$ of them with $T\le|\gamma|\le T+1$, we have
$$\sum_{|\gamma|<t,\gamma\ne0}\frac{1}{|\gamma|}=O((\log t)^2).$$ Therefore, $$\psi_K(t)-t\le Ct^\theta(\log t)^2.$$ Since $\vartheta_K\le\psi_K$, we also have $$r_K(t)\le Ct^\theta(\log t)^2.$$ Because $k(t)>0$ and
$k(t)\le2/(t^2\log t)$ for $t\ge e$, we get
\[
J_K(x)\le C\int_x^\infty t^\theta(\log t)^2k(t)\,dt\le2C\int_x^\infty t^{\theta-2}\log t\,dt=O(x^{\theta-1}\log x).
\]
By Lemma~\ref{lem:decomp} and the fact that $Q_K\le0$, we have $$\log f_K(x)\le J_K(x)+O(1/x),$$ and the upper bound for $\log f_K(x)$ follows. Under $\RH_K(\theta)$, the real zeros obey the same bound as the non-real ones, so that $$|\psi_K(t)-t|\le Ct^\theta(\log t)^2.$$ Since $\psi_K(t)-\vartheta_K(t)=O(\sqrt t\log t)$, the same bound holds for $|r_K|$, hence for $|J_K|$, and $$|Q_K|=O(x^{2\theta-2}(\log x)^3)$$ is even smaller. Without any
hypothesis, we use \eqref{eq:PIT} instead: $|r_K(t)|\le Ct\eta_K(t)$, so that $$J_K(x)\le C\int_x^\infty\eta_K(t)\frac{2dt}{t\log t}.$$ Using the change of variable $t=e^y$ and $\eta_K(e^y)=e^{-c_Kg(y)}$ with $g(y)=y^{3/5}(\log y)^{-1/5}$, this integral transforms to
$$2\int_{\log x}^\infty e^{-c_Kg(y)}y^{-1}dy.$$ 
Next, we take $Y=\log x$. Since
$$
yg'(y)\asymp g(y)
$$
is eventually increasing for all large $y$, we further have
$$
\int_Y^{\infty}e^{-c_Kg(y)}\frac{dy}
{y}=\int_Y^{\infty}\frac{1}{yg'(y)}e^{-c_Kg(y)}
g'(y)\ dy\ll \frac{1}{g(Y)}\int_Y^{\infty}
e^{-c_Kg(y)}g'(y)\ dy=\frac{e^{-c_Kg(Y)}}{c_Kg(Y)}.
$$
But note that
$$
\frac{e^{-c_Kg(\log x)}}{c_Kg(\log x)}=O(\eta_K(x))
$$
holds, which completes the proof.
\end{proof}

\begin{theorem}\label{thm:upper}
Let $\frac12\le\theta<1$ and assume that every non-real zero of $\zeta_K$ has real part at most $\theta$. Then for every $\varepsilon>0$ and all sufficiently large levels $x$,
\[
\beta^*_x>2-\theta-(2+\varepsilon)\frac{\log_2x}{\log x}.
\]
Consequently $C^K_\beta$ holds for every $1<\beta<2-\theta$, and $\beta_c(K)\ge2-\theta$. In particular, $\GRH_K$ implies $\beta_c(K)\ge\frac32$.
\end{theorem}

\begin{proof}
Put $\beta=2-\theta-\eta$ with $\eta=(2+\varepsilon)\log_2x/\log x$. For large $x$ this $\beta$ lies in the compact interval $[\frac{3-\theta}2,2-\theta]\subset(1,\infty)$, so Lemma~\ref{lem:tail} gives
\[
\tau^K_\beta(x)\gg\frac{x^{1-\beta}}{\log x}=\frac{x^{\theta-1}x^\eta}{\log x}=x^{\theta-1}(\log x)^{1+\varepsilon}.
\]
By Lemma~\ref{lem:onesided}, $\log f_K(x)\le C'x^{\theta-1}\log x$. Hence $\tau^K_\beta(x)>\log f_K(x)$ for large $x$, which means $\beta<\beta^*_x$ by Proposition~\ref{prop:interval}. Since $\eta\to0$, every
fixed $\beta<2-\theta$ satisfies $\beta<2-\theta-\eta<\beta^*_x$ for large $x$, so $C^K_\beta$ holds; and $\liminf\beta^*_x\ge2-\theta$.
\end{proof}
\noindent Observe that only the non-real zeros were effective in Theorem~\ref{thm:upper}: real zeros make $\vartheta_K(t)-t$ smaller, and further make $\log f_K$ smaller. Our next result shows that a numerical window above the Hagedorn point is
always admissible.

\begin{theorem}\label{thm:VK}
Let $K$ be any number field and $c_K$ be the Vinogradov-Korobov constant in the prime ideal theorem for $K$. Then for every $0<\kappa< c_K$, we have $$\beta^*_x>1+\kappa(\log x)^{-2/5}(\log_2 x)^{-1/5}$$ for all sufficiently large levels $x$. In particular, for $K=\mathbb Q$ and $0<\kappa<c_0$, this holds at $x=p_m$ in the form 
$$\beta^*_{p_m}>1+\kappa(\log p_m)^{-2/5}(\log_2p_m)^{-1/5}$$ for all sufficiently large $m$.
\end{theorem}

\begin{proof}
Let $x$ be a level and put $\delta=\kappa L(x)/\log x$. Then
$$
1+\delta=1+\kappa(\log x)^{-2/5}(\log_2 x)^{-1/5}.
$$
Clearly, $\delta\to0$ and $\delta\log x=\kappa L(x)\to\infty$, so the second part of Lemma~\ref{lem:tail} applies and gives the following.
\[
\tau_{1+\delta}(x)\ge(1+o(1))\frac{e^{-\kappa L(x)}}{\kappa L(x)+1}.
\]
But by Lemma~\ref{lem:onesided}, we have $$\log f_K(x)\le C''e^{-c_KL(x)}$$ 
for some positive constant $C''$. Since $0<\kappa<c_K$, we have $$e^{-c_KL(x)}=o(e^{-\kappa L(x)}/L(x)).$$ Therefore, $$\tau_{1+\delta}(x)>\log f(x)$$ follows for all large levels $x$. By
Proposition~\ref{prop:interval}, this means that $1+\delta<\beta^*_x$. This finishes the proof.
\end{proof}

\begin{remark}
The width of the window in Theorem 5.3 is dictated by the zero-free region of $\zeta_K$: the proof uses only the size of the error term in the prime ideal theorem. More generally, any type of zero-free region yields in the same manner a window above the Hagedorn point in which all inequalities $C_{\beta}^K(x)$ are validated.
\end{remark}

\section{Lower bounds for $\log f_K$ and the phase diagram}\label{sec:lower}

In this section, our task is to show that non-real zeros force $\log f_K(x)$ to be large for infinitely many $x$. The main tool is Landau's theorem on Mellin transforms of functions of constant sign.

\begin{landau}[{\cite[Lemma~15.1]{MV}}]
Let $G$ be bounded and integrable on every bounded subinterval of $[X,\infty)$ and $G(x)\ge0$ for $x\ge X$. Let $\sigma_c$ be the infimum of the real $\sigma$ for which
$\int_X^\infty G(x)x^{-\sigma-1}dx$ converges. If $\sigma_c>-\infty$, then $F(s)=\int_X^\infty G(x)x^{-s-1}dx$ is analytic in $\operatorname{Re}s>\sigma_c$, and $F$ has no analytic continuation to any
neighbourhood of the point $s=\sigma_c$.
\end{landau}

\noindent We shall use Theorem~L in the following form that suits better to our needs.

\begin{lemma}\label{lem:landaucor}
Let $G$ be as in Theorem~L, and suppose that $F(s)$ converges for $\operatorname{Re}s>0$. Let $\Omega$ be a connected open set containing the half-plane $\operatorname{Re}s>0$ and a real interval $(a,\infty)$,
and let $\mathbb F$ be analytic on $\Omega$ with $\mathbb F=F$ for $\operatorname{Re}s>0$. Assume that the set $\Omega\cap\{\operatorname{Re}s>a\}$ is connected. Then $F(s)$ converges for $\operatorname{Re}s>a$, and
$F=\mathbb F$ on $\Omega\cap\{\operatorname{Re}s>a\}$.
\end{lemma}

\begin{proof}
Suppose that $\sigma_c>a$. The set $\Omega\cap\{\operatorname{Re}s>\sigma_c\}$ is connected, both $F$ and $\mathbb F$ are analytic on it, and they agree on $\operatorname{Re}s>0$; by the identity theorem they agree on the
whole set. Since $\sigma_c$ is a real point of $(a,\infty)\subset\Omega$, the function $\mathbb F$ is analytic on a disc $D$ around $\sigma_c$, and $\mathbb F$ coincides with $F$ on $D\cap\{\operatorname{Re}s>\sigma_c\}$. Hence
$\mathbb F$ is an analytic continuation of $F$ to $D$, which contradicts Theorem~L. Therefore $\sigma_c\le a$. The integral converges for $\operatorname{Re}s>a$, and by the identity theorem $F=\mathbb F$ on the connected
set $\Omega\cap\{\operatorname{Re}s>a\}$.
\end{proof}
\noindent Our next goal is to compute the Mellin transform of $J_K$. For $\operatorname{Re}v>1$ and $j=0,1,2$ put
\[
A_j(v)=\int_2^\infty\frac{r_K(t)}{t^{v+1}(\log t)^j}\,dt .
\]
These integrals converge absolutely for $\operatorname{Re}v\ge1$ by \eqref{eq:PIT}, they define analytic functions on $\operatorname{Re}v>1$, and $$\frac{dA_1}{dv}=-A_0, \ \ \frac{dA_2}{dv}=-A_1$$ hold there.

\begin{lemma}\label{lem:A0}
The function $A_0$ extends to a meromorphic function on $\operatorname{Re}v>\frac12$. Its poles are exactly the zeros $\rho$ of $\zeta_K$ with $\operatorname{Re}\rho>\frac12$; they are simple, and the residue at $\rho$ is
$-m_\rho/\rho$, where $m_\rho$ is the multiplicity of $\rho$.
\end{lemma}

\begin{proof}
For $\operatorname{Re}v>1$, we have $$\int_1^\infty\vartheta_K(t)t^{-v-1}dt=\frac1v\sum_\p\log\Nm\p\,\Nm\p^{-v}$$ and $\int_1^\infty t\cdot t^{-v-1}dt=\frac1{v-1}$. Moreover,
$$-\frac{\zeta_K'}{\zeta_K}(v)=\sum_\p\log\Nm\p\,\Nm\p^{-v}+H_K(v),$$ where $$H_K(v)=\sum_\p\sum_{k\ge2}\log\Nm\p\,\Nm\p^{-kv}$$ converges absolutely and is analytic for $\operatorname{Re}v>\frac12$. Since $r_K(t)=-t$ for
$1\le t<2$, we obtain
\[
A_0(v)=\frac1v\Bigl(-\frac{\zeta_K'}{\zeta_K}(v)-H_K(v)\Bigr)-\frac1{v-1}+e_0(v),
\]
where $e_0(v)=\int_1^2t^{-v}dt$ is an entire function. The function $-\zeta_K'/\zeta_K$ is meromorphic on $\mathbb C$; in $\operatorname{Re}v>\frac12$ its only pole is the pole of $\zeta_K$ at $v=1$, with residue $1$, and the zeros $\rho$, come with
residue $-m_\rho$. At $v=1$ the singular parts $\frac1v\cdot\frac1{v-1}$ and $-\frac1{v-1}$ combine to give $-\frac1v$, which is analytic. Hence the only poles of $A_0$ in $\operatorname{Re}v>\frac12$ are at the zeros, with residue
$-m_\rho/\rho$.
\end{proof}
\noindent For each zero $\rho$ of $\zeta_K$ with $\operatorname{Re}\rho>\frac12$ let $$\ell_\rho=\{\rho-t:\ t\ge0,\ \operatorname{Re}\rho-t>1/2\}$$ be the horizontal segment from $\rho$ to the line $\operatorname{Re}v=\frac12$, and put
$$D=\{\operatorname{Re}v>1/2\}\setminus\bigcup_\rho\ell_\rho.$$ Since only finitely many zeros lie in any bounded region, the union of the segments is closed in the half-plane, and $D$ is open. Every segment
reaches the boundary line, so that $D$ is simply connected. It contains the half-plane $\operatorname{Re}v>\Theta_K$, and its intersection with the real axis is the interval $(\beta^\flat_K,\infty)$.

\begin{lemma}\label{lem:A12}
The functions $A_1$ and $A_2$ extend analytically to $D$. Let $\rho_0$ be a non-real zero with $\operatorname{Re}\rho_0>\frac12$. Then there is no disc $U$ around $\rho_0$ and no analytic function on $U$ that coincides
with $A_1+A_2$ on $U\cap D$.
\end{lemma}

\begin{proof}
By Lemma~\ref{lem:A0}, $A_0$ is analytic on $D$. Since $D$ is simply connected, we have $$A_1(v)=A_1(2)-\int_2^vA_0(w)\,dw,$$ the integral being taken along any path in $D$. This defines an analytic function on $D$; it agrees
with the original $A_1$ on $\operatorname{Re}v>1$, because both have derivative $-A_0$ there and coincide at $v=2$. In the same way, $$A_2(v)=A_2(2)-\int_2^vA_1(w)\,dw$$ is analytic over $D$. Nearby $\rho_0$, we have
$$A_0(w)=-\frac{m}{\rho_0}(w-\rho_0)^{-1}+h(w)$$ with $m=m_{\rho_0}$ and $h$ analytic on a disc $U$ around $\rho_0$. Integrating this equation twice on $U\cap D$, on which $\log(v-\rho_0)$ has a single-valued branch, we find
\[
A_1(v)+A_2(v)=\frac m{\rho_0}\bigl(1-(v-\rho_0)\bigr)\log(v-\rho_0)+h_1(v),
\]
with $h_1$ analytic on $U$. Suppose that $A_1+A_2$ coincided on $U\cap D$ with an analytic function on $U$. Then $\bigl(1-(v-\rho_0)\bigr)\log(v-\rho_0)$ would coincide on $U\cap D$ with a function analytic on $U$. But
the jump of this function across the segment $\ell_{\rho_0}$ equals $2\pi i(1-(v-\rho_0))$, which is nonzero near $\rho_0$, whereas a function analytic on $U$ has no jump. This is a contradiction and completes the proof.
\end{proof}

\begin{lemma}\label{lem:Jmellin}
Let $X\ge2$. For $\operatorname{Re}u>0$ the integral $$\Jc(u)=\int_X^\infty J_K(x)x^{-u-1}dx$$ converges, and
\[
\Jc(u)=\frac1u\Bigl(J_K(X)X^{-u}+e(u)-A_1(u+1)-A_2(u+1)\Bigr)
\]
holds with
$$
e(u)=\int_2^X\frac{r_K(t)k(t)}{t^{u}}\,dt 
$$
The right-hand side is analytic on $\{u:u+1\in D\}$, including at $u=0$. If $\rho_0$ is a non-real zero with $\operatorname{Re}\rho_0>\frac12$, there is no analytic function on a disc around $\rho_0-1$ that
coincides with the right-hand side outside the segment $\ell_{\rho_0}-1$.
\end{lemma}

\begin{proof}
For $\operatorname{Re}u>0$ the function $|r_K(t)|k(t)t^{-\operatorname{Re}u}$ is integrable on $[X,\infty)$ by \eqref{eq:PIT}, so Fubini's theorem gives
\begin{align*}
\Jc(u)&=\int_X^\infty r_K(t)k(t)\int_X^tx^{-u-1}dx\,dt=\int_X^\infty r_K(t)k(t)\frac{X^{-u}-t^{-u}}{u}\,dt\\
&=\frac{J_K(X)X^{-u}}u-\frac1u\int_X^\infty\frac{r_K(t)k(t)}{t^u}dt .
\end{align*}
Since $k(t)t^{-u}=t^{-(u+1)-1}((\log t)^{-1}+(\log t)^{-2})$, one obtains 
$$
\int_X^\infty\frac{r_K(t)k(t)}{t^u}dt=
A_1(u+1)+A_2(u+1)-e(u), 
$$
which gives the claimed formula. The function $e$ is entire, so the right-hand side is analytic wherever
$u+1\in D$ and $u\ne0$. At $u=0$ the bracket equals $$J_K(X)+e(0)-A_1(1)-A_2(1)=J_K(X)-\int_X^\infty r_Kk\,dt=0,$$ so that the singularity of $\frac1u$ is removable. The last assertion follows from Lemma~\ref{lem:A12},
because the factor $\frac1u$ and the functions $J_K(X)X^{-u}$, $e(u)$ are analytic and the factor $\frac1u$ is nonzero near $u=\rho_0-1\ne0$. This finishes the proof.
\end{proof}

\begin{lemma}[Oscillation of $J_K$]\label{lem:omega}
Let $\rho_0=\sigma_0+i\gamma_0$ be a non-real zero of $\zeta_K$ with $\sigma_0>\frac12$ and $\sigma_0>\beta^\flat_K$. Then for every $b>1-\sigma_0$ there are arbitrarily large $x$ with $J_K(x)>x^{-b}$.
\end{lemma}

\begin{proof}
If the statement holds for some $b$, then it holds for every larger $b$. Since $1-\sigma_0<\frac12$, we may therefore assume that $1-\sigma_0<b<\frac12$. Suppose, to the contrary, that $J_K(x)\le x^{-b}$ for all
$x\ge X$. Then $G(x)=x^{-b}-J_K(x)$ is nonnegative and bounded on $[X,\infty)$, and consequently its Mellin transform
\[
F(s)=\int_X^\infty G(x)x^{-s-1}dx=\frac{X^{-b-s}}{b+s}-\Jc(s)
\]
converges for $\operatorname{Re}s>0$. By Lemma~\ref{lem:Jmellin}, the right-hand side, denoted by $\mathbb F(s)$, is analytic on the region $$\Omega=\{s:s+1\in D\}\setminus\{-b\}.$$ This set $\Omega$ is connected and contains the half-plane
$\operatorname{Re}s>0$. Its intersection with the real axis contains the interval $(a,\infty)$ with $a=\max(-b,\beta^\flat_K-1)$, because the real points of $D-1$, that is the real points in $D$ shifted left by one unit, are those greater than $\beta^\flat_K-1$. The resulting set
$\Omega\cap\{\operatorname{Re}s>a\}$ is a half-plane with horizontal segments removed, each segment ending on the line $\operatorname{Re}s=a$ or further left, and it is connected. Lemma~\ref{lem:landaucor} therefore shows that $F(s)$ converges for $\operatorname{Re}s>a$ and that $F=\mathbb F$ on $\Omega\cap\{\operatorname{Re}s>a\}$. In particular, $F$ is analytic on the whole half-plane $\operatorname{Re}s>a$. Now we have
$\operatorname{Re}(\rho_0-1)=\sigma_0-1$, and $\sigma_0-1>-b$, while $\sigma_0-1>\beta^\flat_K-1$ is true by hypothesis. Hence $\rho_0-1$ lies in the half-plane $\operatorname{Re}s>a$, and $F$ is analytic on a disk
around $\rho_0-1$. On this disk, outside of the segment $\ell_{\rho_0}-1$, the function $F$ coincides with $\mathbb F$, and $\frac{X^{-b-s}}{b+s}$ is analytic there. Finally, the analytic function
$$\frac{X^{-b-s}}{b+s}-F(s)$$ on the disk coincides with $\Jc$ outside the segment, which clearly contradicts Lemma~\ref{lem:Jmellin}. Thus, we must have $J_K(x)>x^{-b}$ for arbitrarily large $x$.
\end{proof}
\noindent To carry our findings from $J_K$ to $\log f_K$, we must further control the quadratic term $Q_K$ of Lemma~\ref{lem:decomp}. This is where our critical assumption $\Theta_K<1$ enters the picture.

\begin{proposition}\label{prop:Omega}
Assume $\Theta_K<1$ and $\Theta^\natural_K>\max(\frac12,\beta^\flat_K)$. Then for every $b>1-\Theta^\natural_K$ there are infinitely many levels $x$ satisfying $\log f_K(x)>x^{-b}$.
\end{proposition}

\begin{proof}
Since $\Theta^\natural_K>\beta^\flat_K$, the rightmost zeros are non-real, and this forces $\Theta_K=\Theta_K^\natural$. Each of the numbers $\frac12$, $\beta_K^\flat$, $2\Theta_K-1$ and $1-b$ is smaller than $\Theta^\natural_K$; for $2\Theta_K-1$,
this specifically needs the assumption $\Theta_K<1$. By the definition of $\Theta^\natural_K$ as the supremum, there should be a non-real zero $\rho_0=\sigma_0+i\gamma_0$ with $\sigma_0$ larger than all four numbers. Since $\sigma_0>2\Theta_K-1$ and
$\sigma_0>1-b$, we can choose $b'$ subject to inequalities
\[
1-\sigma_0<b'<\min\bigl(b,\ 2(1-\Theta_K)\bigr).
\]
We may also take $\theta$ with $$\Theta_K<\theta<1-\frac{b'}{2}.$$ By Lemma~\ref{lem:omega}, applied with these values of $\rho_0$ and $b'$, we can deduce that there are arbitrarily large $x$ with $J_K(x)>x^{-b'}$. Furthermore, $\RH_K(\theta)$ holds, so that Lemma~\ref{lem:onesided} gives
$$|\varepsilon_K(x)|\le Cx^{\theta-1}(\log x)^2,$$ 
and as a result
$$|Q_K(x)|=O(x^{2\theta-2}(\log x)^4)$$ follows. By the choice of $\theta$, we have $2\theta-2<-b'$, so that $Q_K(x)=o(x^{-b'})$, and also $O(1/x)=o(x^{-b'})$ holds. Lemma~\ref{lem:decomp}
then guarantees that $$\log f_K(x)>\frac12x^{-b'}$$ for arbitrarily large $x$. Finally, let $q$ be the largest level that does not exceed $x$. Then by \eqref{eq:PIT}, there is a prime ideal with norm in $(x/2,x]$ when $x$ is large enough. Thus, we have
$q>x/2$, and $f_K(q)=f_K(x)$. Since $b'<b$, we have $$\frac12x^{-b'}>(x/2)^{-b}>q^{-b}$$ for large $x$, and therefore $\log f_K(q)>q^{-b}$ for infinitely many $q$. This completes the proof.
\end{proof}

\begin{theorem}[Phase diagram]\label{thm:phaseK}
Assume $\Theta_K<1$ and $\Theta_K^\natural>\max(\frac12,\beta_K^\flat)$. Then $$\beta_c(K)=2-\Theta^\natural_K.$$ More precisely, $C^K_\beta$ holds for every $1<\beta<2-\Theta^\natural_K$, and for every $\beta>2-\Theta_K^\natural$ the
inequality $C^K_\beta(x)$ fails for infinitely many levels $x$.
\end{theorem}

\begin{proof}
Every non-real zero has real part at most $\Theta^\natural_K$, so Theorem~\ref{thm:upper} can be applied with any $\theta\in(\Theta^\natural_K,1)$ to show that $C^K_\beta$ holds for every $\beta<2-\theta$. Letting
$\theta\downarrow\Theta^\natural_K$, we obtain $C^K_\beta$ for every $\beta<2-\Theta_K^\natural$. This shows that $$\beta_c(K)\ge2-\Theta^\natural_K.$$ Next let $\beta>2-\Theta_K^\natural$, and choose $b$ with
$$1-\Theta^\natural_K<b<\beta-1.$$ By Proposition~\ref{prop:Omega}, there are infinitely many levels $x$ with $\log f_K(x)>x^{-b}$. It follows from Lemma~\ref{lem:tail} that $$\tau^K_\beta(x)=O\left(\frac{x^{1-\beta}}{\log x}\right).$$ 
Note that
$x^{1-\beta}=o(x^{-b})$ because $\beta-1>b$. Combining these facts, we see that $$\log f_K(x)>\tau^K_\beta(x)$$ holds for infinitely many levels, that is, $C^K_\beta(x)$ fails infinitely often and, therefore, $\beta_c(K)\le\beta$ follows from Proposition~\ref{prop:interval}.
Since $\beta>2-\Theta^\natural_K$ was arbitrary, the converse inequality $$\beta_c(K)\leq 2-\Theta^\natural_K$$ is also proven. This finishes the proof.
\end{proof}
\noindent The following theorem shows that hypothesis $\Theta^\natural_K>\beta^\flat_K$ is indispensable and can not be dropped.

\begin{theorem}[Invisibility of real zeros]\label{thm:siegel}
Assume that $\zeta_K$ has a real zero $\beta^\flat\in(\frac12,1)$ of multiplicity $m$ such that $\beta^\flat>\Theta^\natural_K$. Then
\[
\log f_K(x)=-\frac{(m+o(1))\,x^{\beta^\flat-1}}{\beta^\flat(1-\beta^\flat)\log x}\qquad(x\to\infty).
\]
Consequently $f_K(x)<1$ for all large $x$, $\beta^*_x=\infty$ for all large levels $x$, and $\beta_c(K)=\infty$, although $\GRH_K$ is false.
\end{theorem}

\begin{proof}
We may take $\beta^\flat$ to be the largest of real zeros. Choose $\theta'$ with $$\max(\Theta_K^\natural,\beta',\frac12)<\theta'<\beta^\flat,$$ where $\beta'$ is the largest real zero smaller than $\beta^\flat$ (or $\frac12$). In
\eqref{eq:explicit} with $T=t$, the zero $\beta^\flat$ contributes $-mt^{\beta^\flat}/\beta^\flat$, the other real zeros contribute $O(t^{\beta'})$, and, as in the proof of Lemma~\ref{lem:onesided}, the non-real zeros contribute
$O(t^{\Theta_K^\natural}(\log t)^2)$. Together with $$\psi_K(t)-\vartheta_K(t)=O(\sqrt t\log t),$$ this gives $$r_K(t)=-\frac m{\beta^\flat}t^{\beta^\flat}+O(t^{\theta'}).$$ Inserting this into the definition of $J_K$ and then integrating,
\[
J_K(x)=-\frac m{\beta^\flat}\int_x^\infty\frac{t^{\beta^\flat-2}}{\log t}\Bigl(1+\frac1{\log t}\Bigr)dt+O(x^{\theta'-1})=-\frac{(m+o(1))x^{\beta^\flat-1}}{\beta^\flat(1-\beta^\flat)\log x},
\]
where we used the asymptotic evaluation
$$\int_x^\infty t^{\beta^\flat-2}(\log t)^{-1}dt\sim \frac{x^{\beta^\flat-1}}{(1-\beta^\flat)\log x}$$ 
and the assumption $\theta'<\beta^\flat$. Moreover, $\varepsilon_K(x)=O(x^{\beta^\flat-1})$, so that $Q_K(x)=O(x^{2\beta^\flat-2})$, and both
$Q_K(x)$ and $O(1/x)$ are $o(x^{\beta^\flat-1}/\log x)$ because of $0<\beta^\flat<1$. Lemma~\ref{lem:decomp} now provides us with the desired asymptotic formula. Since its right-hand side is negative for large $x$, we get $f_K(x)<1$, and the
remaining assertions follow from Proposition~\ref{prop:interval}.
\end{proof}

\begin{remark}
Theorem~\ref{thm:siegel} applies in particular to a hypothetical Siegel zero. The mechanism is transparent from the explicit formula: a real zero contributes a term of constant negative sign to
$\vartheta_K(t)-t$, and this has the effect of pushing $f_K$ below $1$. Only non-real zeros can produce oscillations, and such oscillations can make $f_K$ exceed $1$. For $K=\mathbb Q$, this phenomenon does not occur, since
$\zeta(\sigma)<0$ for $0<\sigma<1$.
\end{remark}

\begin{corollary}\label{cor:GRHcrit}
Assume $\Theta_K<1$ and that $\zeta_K$ has no real zero in $(\frac12,1)$, and let $\frac12\le\theta<1$. Then $\RH_K(\theta)$ holds if and only if $C^K_\beta$ holds for every $1<\beta<2-\theta$, and this is the case if and
only if $$\beta_c(K)\ge2-\theta.$$ In particular $\GRH_K$ holds if and only if $\beta_c(K)\ge\frac32$. If $\GRH_K$ fails, then $\beta_c(K)=2-\Theta_K$.
\end{corollary}

\begin{proof}
The second equivalence follows from Proposition~\ref{prop:interval}. Assume then $\RH_K(\theta)$. Then in particular, every non-real zero has real part at most $\theta$, and Theorem~\ref{thm:upper} shows that $C^K_\beta$ holds for every
$1<\beta<2-\theta$. Conversely, assuming that $\RH_K(\theta)$ fails, we have $\Theta_K>\theta\ge\frac12$. Since $\zeta_K$ has no real zero in $(\frac12,1)$, note that $\beta^\flat_K=\frac12$, and the zeros with real part greater
than $\frac12$ are non-real. Hence we obtain $$\Theta_K^\natural=\Theta_K>\frac12=\max(\frac12,\beta^\flat_K).$$ 
Theorem~\ref{thm:phaseK} now gives $\beta_c(K)=2-\Theta_K<2-\theta$. Therefore, by Proposition~\ref{prop:interval}, there is
$\beta<2-\theta$ for which $C^K_\beta$ fails. This proves the first equivalence, and the case $\theta=\frac12$ recovers the statement about $\GRH_K$. The last claim was obtained in the course of the proof.
\end{proof}

\section{The rational case}\label{sec:Q}

For $K=\mathbb Q$ the results of Sections~\ref{sec:upper} and \ref{sec:lower} apply with $\Theta^\natural=\Theta$ and $\beta^\flat=\frac12$, and Nicolas' theorem supplies the information that our methods need as an ingredient.

\begin{nicolas}[\cite{Ni}]
If $\RH$ is true, then $f(p_m)<1$ for every $m\ge1$. If $\RH$ is false, then $f(p_m)<1$ for infinitely many $m$ and $f(p_m)>1$ for infinitely many $m$; moreover, there is $b_0\in(0,\frac12)$ such that
$$\log f(x)=\Omega_\pm(x^{-b_0}).$$
\end{nicolas}

\begin{theorem}\label{thm:Q}
If $\RH$ is true, then $\beta^*_{p_m}=\infty$ for every $m$, and in particular $\beta_c(\mathbb Q)=\infty$. If $\frac12<\Theta<1$, then $\beta_c(\mathbb Q)=2-\Theta$. If $\Theta=1$, then $\beta_c(\mathbb Q)\le1+b_0<\frac32$.
Consequently, for every $\beta\ge\frac32$, $\RH$ holds if and only if $C_\beta$ holds. Moreover, for $\frac12\le\theta<1$, $\RH(\theta)$ implies $C_\beta$ for every $1<\beta<2-\theta$; and if $\theta=\frac12$ or $\Theta<1$,
then conversely $C_\beta$ for every $1<\beta<2-\theta$ implies $\RH(\theta)$.
\end{theorem}

\begin{proof}
If $\RH$ is true, Theorem~N gives $f(p_m)<1$, hence $\beta^*_{p_m}=\infty$ by Proposition~\ref{prop:interval}. If $\frac12<\Theta<1$, the hypotheses of Theorem~\ref{thm:phaseK} hold, and $\beta_c(\mathbb Q)=2-\Theta$. If
$\Theta=1$, then let $\beta>1+b_0$. By Theorem~N, there is $B>0$ such that $$\log f(p_m)\ge Bp_m^{-b_0}$$ holds for infinitely many $m$ (recall that $f$ is constant between consecutive primes), while
$$\tau_\beta(p_m)=O\left(\frac{p_m^{1-\beta}}{\log p_m}\right)=o(p_m^{-b_0})$$
by Lemma~\ref{lem:tail}. Hence $C_\beta(p_m)$ fails infinitely often, and $\beta_c(\mathbb Q)\le\beta$. Letting $\beta\downarrow1+b_0$ gives $\beta_c(\mathbb Q)\le1+b_0$.

Next, let $\beta\ge\frac32$. If $\RH$ is true, then $C_\beta$ is valid because $\beta_c(\mathbb Q)=\infty$. If $\RH$ is false, then $\frac12<\Theta<1$ and $\beta_c(\mathbb Q)=2-\Theta<\frac32$, or $\Theta=1$ and
$\beta_c(\mathbb Q)<\frac32$; in both cases $\beta>\beta_c(\mathbb Q)$, so $C_\beta$ fails by Proposition~\ref{prop:interval}. This proves the equivalence for $\beta\ge\frac32$.

The implication from $\RH(\theta)$ to $C_\beta$ for $\beta<2-\theta$ is Theorem~\ref{thm:upper}. For the converse, assume that $\RH(\theta)$ fails, that is $\Theta>\theta$. If $\Theta<1$, then $\beta_c(\mathbb Q)=2-\Theta<2-\theta$. If
$\Theta=1$ and $\theta=\frac12$, then $\beta_c(\mathbb Q)<\frac32=2-\theta$. In both cases, Proposition~\ref{prop:interval} gives the existence of some $\beta<2-\theta$ for which $C_\beta$ fails.
\end{proof}

\begin{remark}
The restriction $\theta=\frac12$ or $\Theta<1$ in the converse concerns only the case $\Theta=1$, in which Lemma~\ref{lem:decomp} does not separate $J$ from the quadratic remainder $Q$. Any vertical zero-free strip
$\operatorname{Re}s>1-\eta$ with $\eta>0$ is capable of distinguishing the sizes of $J$ and $Q$. Theorem N provides only an exponent $b_0<\frac12$, but our argument would need the stronger condition $b_0<1-\theta$.
\end{remark}

This is the right place to translate these statements into inequalities for the truncated sums of Section~\ref{sec:APU}. To this end,  let $\mathcal E(n,m)$ denote the first bound of Theorem~\ref{thm:APU} when $m$ is fixed, and the second bound
when $m=[c\log n/\log_2n]$ with $0<c\le\frac12$. For $\beta>1$ consider the inequality of the shape
\begin{equation}\label{eq:Sbeta}
\sm_{d\le n}\frac1d>\frac{e^\gamma}{\zeta(\beta)}\log_2N_m\prod_{p\le p_m}\Bigl(1-\frac1{p^\beta}\Bigr)^{-1}+\mathcal E(n,m).
\end{equation}

\begin{corollary}\label{cor:sum}
Let $\beta>1$. If $\beta<\beta_c(\mathbb Q)$, then \eqref{eq:Sbeta} holds for every large enough but fixed $m$ and all sufficiently large $n$, and it also holds with $m=[c\log n/\log_2n]$ for all sufficiently large $n$. If
$\beta>\beta_c(\mathbb Q)$, then there are infinitely many $m$ for which \eqref{eq:Sbeta} fails for every $n$. Consequently, for every $\beta\ge\frac32$, $\RH$ holds if and only if \eqref{eq:Sbeta} holds in the first regime, and
if and only if it holds in the second regime. The same equivalences hold between $\RH(\theta)$ and the validity of \eqref{eq:Sbeta} for all $1<\beta<2-\theta$, provided $\theta=\frac12$ or $\Theta<1$.
\end{corollary}

\begin{proof}
Since $$\zeta(\beta)^{-1}\prod_{p\le p_m}(1-p^{-\beta})^{-1}=e^{-\tau_\beta(p_m)},$$ the right-hand side of \eqref{eq:Sbeta} becomes $$e^\gamma\log_2N_m\,e^{-\tau_\beta(p_m)}+\mathcal E(n,m).$$ By Theorem~\ref{thm:APU}, the left-hand side is
$$\frac{N_m}{\varphi(N_m)}+E$$ with $0<-E\le\mathcal E(n,m)$. Hence \eqref{eq:Sbeta} would easily follow from the inequality $M_\beta(m)>2\mathcal E(n,m)$ which is valid for the margin
\[
M_\beta(m)=\frac{N_m}{\varphi(N_m)}-e^\gamma\log_2N_m\,e^{-\tau_\beta(p_m)}=e^\gamma\log_2N_m\bigl(e^{-\log f(p_m)}-e^{-\tau_\beta(p_m)}\bigr).
\]
Assume $\beta<\beta_c(\mathbb Q)$ and choose $\beta'$ with $\beta<\beta'<\beta_c(\mathbb Q)$. By Proposition~\ref{prop:interval}, $\log f(p_m)<\tau_{\beta'}(p_m)$ holds for all large $m$, and therefore, we have
$$M_\beta(m)\ge e^\gamma\log_2N_m(e^{-\tau_{\beta'}(p_m)}-e^{-\tau_\beta(p_m)}).$$ 
By Lemma~\ref{lem:tail}, $\tau_{\beta'}(p_m)=o(\tau_\beta(p_m))$ and $\tau_\beta(p_m)\to0$, so the bracket above is $$e^{-\tau_{\beta'}(p_m)}-e^{-\tau_\beta(p_m)}=(1+o(1))\tau_\beta(p_m).$$ Using
$\log_2N_m\sim\log p_m$, we easily arrive at $$M_\beta(m)\ge(e^\gamma+o(1))(\beta-1)^{-1}p_m^{1-\beta}>0$$ for large $m$. For fixed $m$, this positive number obviously exceeds $2\mathcal E(n,m)$ as soon as $n$ is large, since $\mathcal E(n,m)\to0$. If
$m=[c\log n/\log_2n]$, then $$p_m\sim m\log m\sim c\log n,$$ and consequently, $$M_\beta(m)\gg(\log n)^{1-\beta},$$ whereas, for $0<c\leq \frac{1}{2}$,
$$2\mathcal E(n,m)\le2n^{2c-1}\exp\left(-(1+o(1))\frac{c\log n\log_3n}{\log_2n}\right)= o((\log n)^{1-\beta}),$$
because the exponential factor decays faster than any power of $\log n$. This proves the first assertion.

Assume now $\beta>\beta_c(\mathbb Q)$. By Proposition~\ref{prop:interval} there are infinitely many $m$ with $\log f(p_m)\ge\tau_\beta(p_m)$, that is $$\frac{N_m}{\varphi(N_m)}\le e^\gamma\log_2N_me^{-\tau_\beta(p_m)}.$$ For each such $m$ and
every $n$, we have $$\sm_{d\le n}\frac1d<\frac{N_m}{\varphi(N_m)}$$ since $E<0$. Therefore, \eqref{eq:Sbeta} fails. As the mapping $$n\mapsto\left[\frac{c\log n}{\log_2n}\right]$$ is eventually nondecreasing and increases by at most $1$ at each step,
every large $m$ arises in the second regime. The equivalences now follow from Theorem~\ref{thm:Q}.
\end{proof}

\section{The regime of the generalised Riemann hypothesis}\label{sec:GRH}

Under $\GRH_K$, Theorem~\ref{thm:upper} gives $\beta_c(K)\ge\frac32$, and Proposition~\ref{prop:interval} shows that $\beta_c(K)=\infty$ exactly when $f_K(x)\le1$ for all large levels, while $\beta_c(K)=\frac32$ when
$\log f_K(x)$ exceeds a constant multiple of $x^{-1/2}/\log x$ infinitely often. The decision is made by the second order terms in the asymptotic of $\log f_K$. We may use the integrated explicit formula: for $x\ge2$,
\begin{equation}\label{eq:psi1}
\psi_{1,K}(x)=\int_0^x\psi_K(t)\,dt=\frac{x^2}2-\sum_\rho\frac{x^{\rho+1}}{\rho(\rho+1)}+O(x\log x),
\end{equation}
where the sum over the nontrivial zeros converges absolutely. This follows from the contour integration of $$-\frac{\zeta_K'}{\zeta_K}(s)\frac{x^{s+1}}{s(s+1)}$$ in a standard and well known way (see \cite[Ch.~IV]{In} for $K=\mathbb Q$); the
term $O(x\log x)$ collects the contributions of the double poles at $s=0$ and $s=-1$ and of the trivial zeros. We are now ready to obtain an explicit formula that connects $\log f_K(x)$ to the zeros of the Dedekind zeta function of $K$.

\begin{theorem}\label{thm:GRHasymp}
Assume $\GRH_K$. Then, as $x\to\infty$,
\[
\sqrt x\log x\,\log f_K(x)=-2-\sum_\gamma\frac{x^{i\gamma}}{\frac14+\gamma^2}+O\Bigl(\frac1{\log x}\Bigr),
\]
where $\gamma$ runs over the ordinates of all nontrivial zeros of $\zeta_K$, counted with multiplicity. The series converges absolutely and is real, since the zeros are symmetric about the real axis.
\end{theorem}

\begin{proof}
For simplicity, write $L=\log x$. By Lemma~\ref{lem:onesided} with $\theta=\frac12$, we have $$\varepsilon_K(x)=O(x^{-1/2}L^2),$$ hence $$Q_K(x)=O(x^{-1}L^3);$$ together with the term $O(1/x)$ of Lemma~\ref{lem:decomp}, all these terms are
$O(x^{-1/2}L^{-2})$. It therefore suffices to show that
\begin{equation}\label{eq:Jasymp}
J_K(x)=\frac1{\sqrt xL}\Bigl(-2-\sum_\gamma\frac{x^{i\gamma}}{\frac14+\gamma^2}\Bigr)+O\Bigl(\frac1{\sqrt xL^2}\Bigr).
\end{equation}
We write $$r_K(t)=(\psi_K(t)-t)-(\psi_K(t)-\vartheta_K(t))$$ and then treat the two parts on the right hand side separately. The second part is governed by the squares and higher powers of prime ideals: $$\psi_K(t)-\vartheta_K(t)=\vartheta_K(t^{1/2})+\sum_{k\ge3}\vartheta_K(t^{1/k}).$$ Under $\GRH_K$, we have $$\vartheta_K(y)=y+O(\sqrt y(\log y)^2),$$ and the
sum over $k\ge3$ has $O(\log t)$ terms, each $O(t^{1/3})$. Therefore, $$\psi_K(t)-\vartheta_K(t)=t^{1/2}+O(t^{1/3}\log t).$$ Integrating against the kernel $k(t)$, and using integration by parts, we infer that
$$\int_x^\infty t^{-3/2}(\log t)^{-1}dt=2x^{-1/2}L^{-1}-2\int_x^\infty t^{-3/2}(\log t)^{-2}dt,$$ which in turn leads to
\[
\int_x^\infty(\psi_K(t)-\vartheta_K(t))k(t)\,dt=\frac{2}{\sqrt xL}+O\Bigl(\frac1{\sqrt xL^2}\Bigr).
\]
To tackle the first part, put $$E_1(t)=\psi_{1,K}(t)-t^2/2.$$ We know for almost all $t$ (in the sense of Lebesgue measure) that $$\frac{dE_1}{dt}=\psi_K(t)-t.$$ Moreover, $E_1$ is an absolutely continuous function. By \eqref{eq:psi1}, we also have $$E_1(t)=-\sum_\rho\frac{t^{\rho+1}}{\rho(\rho+1)}+\ell(t)$$ with
$\ell(t)=O(t\log t)$. Under $\GRH_K$, the series is dominated by $$t^{3/2}\sum_\rho|\rho(\rho+1)|^{-1}=O(t^{3/2}).$$ In particular, this leads to $E_1(t)=O(t^{3/2})$. Integration by parts then gives
\[
\int_x^\infty(\psi_K(t)-t)k(t)\,dt=-E_1(x)k(x)-\int_x^\infty E_1(t)k'(t)\,dt .
\]
Since $$k(t)\le \frac{2}{t^2\log t}$$ and $$|k'(t)|\le\frac{4}{t^{3}\log t}$$ for large $t$, the contribution of $\ell(t)$ is absorbed to $O(1/x)$. The series for $E_1$ converges uniformly over compact sets and is dominated by
$Ct^{3/2}$, for some positive constant $C$, which is integrable against $|k'(t)|$ over $[x,\infty)$. This justifies that termwise integration is permissible. For each individual zero, integration by parts gives
$$\int_x^\infty t^{\rho+1}k'(t)\,dt=-x^{\rho+1}k(x)-(\rho+1)I(\rho)$$ with $$I(\rho)=\int_x^\infty t^\rho k(t)\,dt.$$ Coupling these with the boundary terms, we find
\begin{align*}
\int_x^\infty(\psi_K(t)-t)k(t)\,dt&=\sum_\rho\frac{1}{\rho(\rho+1)}\Bigl(x^{\rho+1}k(x)-x^{\rho+1}k(x)-(\rho+1)I(\rho)\Bigr)+O\Bigl(\frac1x\Bigr)\\
&=-\sum_\rho\frac{I(\rho)}\rho+O\Bigl(\frac1x\Bigr).
\end{align*}
It remains to evaluate $I(\rho)$. For this, we define the quantities $$a=\int_x^\infty t^{\rho-2}(\log t)^{-1}dt,$$ $$b=\int_x^\infty t^{\rho-2}(\log t)^{-2}dt$$ and $$c=\int_x^\infty t^{\rho-2}(\log t)^{-3}dt.$$ Then note that $I(\rho)=a+b$. Integrating by parts with
$t^{\rho-2}dt=d\bigl(t^{\rho-1}/(\rho-1)\bigr)$, we obtain $a$ and $b$ explicitly in the forms
\[
a=\frac{x^{\rho-1}}{(1-\rho)L}-\frac{b}{1-\rho},\qquad b=\frac{x^{\rho-1}}{(1-\rho)L^2}-\frac{2c}{1-\rho}.
\]
Moreover $c$ can be estimated to give
$$
|c|\le\int_x^\infty\frac{t^{-3/2}}{(\log t)^3}dt\le\frac{2}{\sqrt xL^3},
$$
where we used $|t^{\rho-2}|=t^{-3/2}$. Combining the above, we obtain $$\frac{I(\rho)}{\rho}=\frac{x^{\rho-1}}{\rho(1-\rho)L}-\frac{b}{1-\rho},$$ 
where
\[
\Bigl|\frac b{1-\rho}\Bigr|\le\frac{1}{\sqrt x|1-\rho|^2}\Bigl(\frac1{L^2}+\frac4{L^3}\Bigr).
\]
To wrap up, note that for $\rho=\frac12+i\gamma$, we have $\rho(1-\rho)=\frac14+\gamma^2$ and $x^{\rho-1}=x^{-1/2}x^{i\gamma}$, and $$\sum_\rho|1-\rho|^{-2}=\sum_\rho(\frac14+\gamma^2)^{-1}<\infty.$$ Finally, this leads to
\[
\int_x^\infty(\psi_K(t)-t)k(t)\,dt=-\frac1{\sqrt xL}\sum_\gamma\frac{x^{i\gamma}}{\frac14+\gamma^2}+O\Bigl(\frac1{\sqrt xL^2}\Bigr).
\]
Subtracting the contribution of $\psi_K-\vartheta_K$ computed above from this gives \eqref{eq:Jasymp}, and the theorem follows.
\end{proof}
\noindent This is the right place to lay out the structure of the invariant $S_K$ in Theorem 1.5 by writing it as a series over the critical zeros of $\zeta_K$. Indeed, the sum of the coefficients from Theorem~\ref{thm:GRHasymp} can be computed with the help of the relevant functional equations.

\begin{proposition}\label{prop:SK}
For any number field $K$, write $$S_K=\sum_\rho\frac1{\rho(1-\rho)},$$ as a sum over the nontrivial zeros of $\zeta_K$ with multiplicity. Then, unconditionally, we have
\[
S_K=2+2\gamma_K+\log|d_K|-r_1(\gamma_{\mathbb Q}+\log4\pi)-2r_2(\gamma_{\mathbb Q}+\log2\pi),
\]
where
$$
\gamma_K=\lim_{s\to1}\Bigl(\frac{\zeta_K'}{\zeta_K}(s)+\frac1{s-1}\Bigr)
$$
is the Euler-Kronecker constant, and $r_1, 2r_2$ are the number of real and complex embeddings, respectively, of $K$. Under $\GRH_K$, we have the alternative representation
$$S_K=\sum_\gamma\frac{1}{\frac14+\gamma^2}.$$ If $K$ is a quadratic field with character $\chi=\chi_{d_K}$, then we have $$\gamma_K=\gamma_{\mathbb Q}+\frac{L'}{L}(1,\chi).$$ Consequently,
$$
S_K=
\begin{cases}
\log\frac{|d_K|}{4\pi^2}+2+2\frac{L'}{L}(1,\chi) & \text{if } d_K<0,\\
\log\frac{d_K}{16\pi^2}+2+2\frac{L'}{L}(1,\chi) & \text{if } d_K>0.
\end{cases}
$$
\end{proposition}

\begin{proof}
Let $$\xi_K(s)=s(s-1)|d_K|^{s/2}\Gamma_\mathbb R(s)^{r_1}\Gamma_\mathbb C(s)^{r_2}\zeta_K(s)$$
be the completed zeta function with real and complex gamma-factors given by
$$\Gamma_\mathbb R(s)=\pi^{-s/2}\Gamma(s/2),\ \ \Gamma_\mathbb C(s)=2(2\pi)^{-s}\Gamma(s).$$ This is an entire function of order one whose zeros are
the nontrivial zeros of $\zeta_K$, and it satisfies the reflection formula $$\xi_K(s)=\xi_K(1-s).$$ By Hadamard's factorization theorem, $$\frac{\xi_K'}{\xi_K}(s)=B_K+\sum_\rho\bigl(\frac1{s-\rho}+\frac1\rho\bigr)$$
holds for some constant $B_K$, where the series over the zeros converges absolutely. Inserting $s=0$, we obtain
$$\frac{\xi_K'}{\xi_K}(0)=B_K,$$ and similarly at $s=1$, the same formula gives $$\frac{\xi_K'}{\xi_K}(1)=B_K+\sum_\rho\left(\frac1{1-\rho}+\frac1\rho\right)=B_K+S_K.$$ Moreover, the reflection formula implies that $$\frac{\xi_K'}{\xi_K}(0)=-\frac{\xi_K'}{\xi_K}(1).$$ Therefore, a comparison shows that
$$S_K=2\frac{\xi_K'}{\xi_K}(1).$$ On the other hand, differentiating the logarithm of the definition of $\xi_K$ at $s=1$ gives the alternative representation
$$\frac{\xi_K'}{\xi_K}(1)=1+\gamma_K+\frac12\log|d_K|+r_1\frac{\Gamma_\mathbb R'}{\Gamma_\mathbb R}(1)+r_2\frac{\Gamma_\mathbb C'}{\Gamma_\mathbb C}(1),$$ where the term $1$ comes from the factor $s$ and the terms $$\frac1{s-1}+\frac{\zeta_K'}{\zeta_K}(s)$$
contribute $\gamma_K$ in the limit as $s$ tends to 1. Combining the above two formulas, we may write
$$
S_K=2+2\gamma_K+\log|d_K|+2r_1\frac{\Gamma_\mathbb R'}{\Gamma_\mathbb R}(1)+2r_2\frac{\Gamma_\mathbb C'}{\Gamma_\mathbb C}(1).
$$
At this point, let us introduce the instrumental digamma function (not to be confused with the Chebyshev's $\psi$ function in this context) in the form,
$$
\psi(s)=\frac{\Gamma'}{\Gamma}(s)
$$
which is an analytic function in the complex plane except at zero and negative integers, where it has simple poles. From the definitions, we know that
$$
\frac{\Gamma_\mathbb R'}{\Gamma_\mathbb R}(s)
=-\frac{\log \pi}{2}+\frac{1}{2}
\frac{\Gamma'}{\Gamma}(s/2)=-\frac{\log \pi}{2}+\frac{1}{2}\psi(s/2)
$$
and
$$
\frac{\Gamma_\mathbb C'}{\Gamma_\mathbb C}(s)=
-\log 2\pi+\frac{\Gamma'}{\Gamma}(s)=
-\log 2\pi+\psi(s).
\ \ \ \ \ \
$$
Using the well known special values of the digamma function, we have
$$
\psi(1)=-\gamma_{\mathbb Q}, \ \
\psi(1/2)=-2\log 2-\gamma_{\mathbb Q}.
$$
Therefore, taking $s=1$, we deduce the evaluations
$$\frac{\Gamma_\mathbb R'}{\Gamma_\mathbb R}(1)=-\frac{\log\pi}{2}+\frac12\psi(1/2)=-\frac12(\gamma_{\mathbb Q}+\log4\pi)$$ and 
$$
\frac{\Gamma_\mathbb C'}{\Gamma_\mathbb C}(1)=-\log2\pi+\psi(1)=-(\gamma_{\mathbb Q}+\log2\pi).
\ \ \ \
$$ 
Inserting these evaluations, we complete the verification of the main representation of $S_K$. Of course, under $\GRH_K$,
$\rho(1-\rho)=\frac14+\gamma^2$, and we obtain the second representation for $S_K$. To justify the last representation according to the cases when $d_K$ is positive or negative and $K$ is a quadratic field, note that the Dedekind zeta function factors to the Riemann zeta function and the Dirichlet $L$-function for the corresponding real character in the form
$$
\zeta_K(s)=\zeta(s)\,L(s,\chi).
$$
By logarithmic differentiation and then taking the limit as $s$ tends to 1, we easily obtain
$$\gamma_K=\gamma+\frac{L'}{L}(1,\chi).$$
Finally, note that when $d_K<0$, $K$ is an imaginary quadratic field and $r_1=0, r_2=1$. If $d_K>0$, then $K$ is a real quadratic field and $r_1=2, r_2=0$. Thus 
the last representation follows by substitution of these values. This completes the proof.
\end{proof}
\noindent Our final result severely limits the values of $\beta_c(K)$ to only $3/2$ and $\infty$ according to the behavior of the invariant $S_K$.
\begin{theorem}\label{thm:dichotomy}
Assume $\GRH_K$ for a number field $K$. If $S_K<2$, then $f_K(x)<1$ for all large $x$, and therefore $\beta_c(K)=\infty$. Assume in addition that $\zeta_K(\frac12)\ne0$ and that the distinct positive ordinates of the zeros of $\zeta_K$
are linearly independent over $\mathbb Q$. If $S_K>2$, then $$\limsup_{x\to\infty}\left(\sqrt x\log x\,\log f_K(x)\right)=S_K-2;$$ in particular $f_K(x)>1$ for arbitrarily large $x$, and $\beta_c(K)=\frac32$. Finally, under $\GRH_K$ the
inequality $C^K_{3/2}$ holds if $S_K<4$, and under the additional hypotheses it fails if $S_K>4$.
\end{theorem}

\begin{proof}
Note that the nontrivial zeros come in conjugate pairs with same multiplicity, and $$x^{i\gamma}+x^{-i\gamma}=\cos (\gamma \log x)+\cos(-\gamma\log x).$$
Since $\cos(\gamma\log x)\geq -1$ for every ordinate $\gamma$ of a nontrivial zero (including $\gamma=0$), it is now clear that for every $x$, 
$$
-\sum_\gamma \frac{x^{i\gamma}}{\frac14+\gamma^2}\le S_K
$$
holds.
If $S_K<2$, then Theorem~\ref{thm:GRHasymp} gives $$\sqrt x\log x\log f_K(x)\le-2+S_K+O(1/\log x)<0$$ for all large $x$, so that $f_K(x)<1$ for all large $x$, and
Proposition~\ref{prop:interval} now gives $\beta_c(K)=\infty$.

If $\zeta_K$ does not vanish at $1/2$, then the possibility $\gamma=0$ is discarded and the same sum may be written as $$\sum_{\gamma>0}\frac{2m_\gamma\cos(\gamma\log x)}{\frac14+\gamma^2},$$ 
where $m_\gamma$ is the corresponding multiplicity.
Let $\varepsilon>0$, and choose $T$ such that the terms with $\gamma>T$ contribute in absolute value at most $\varepsilon$ to the series representing
$S_K$. By Kronecker's approximation theorem, applied to the finitely many linearly independent numbers $\gamma\in(0,T]$ (this is where discarding $\gamma=0$ becomes essential), there are arbitrarily large values of $x$ for which $$\cos(\gamma\log x)<-1+\varepsilon$$ for all these $\gamma$ under consideration. With the same values of $x$, we can now assert that
$$-\sum_\gamma \frac{x^{i\gamma}}{\frac14+\gamma^2}\ge(1-\varepsilon)(S_K-\varepsilon)-\varepsilon.$$ Since $\varepsilon$ is arbitrary, our findings above show that 
$$
\limsup_{x\rightarrow \infty}
\left(-\sum_\gamma \frac{x^{i\gamma}}
{\frac14+\gamma^2}\right)=S_K.
$$
Now Theorem~\ref{thm:GRHasymp} gives that the $\limsup$ of $\sqrt x\log x\log f_K(x)$ is $S_K-2$ as claimed. If $S_K>2$, then it follows from this that $$\log f_K(x)\ge\frac{S_K-2}{2}\cdot\frac1{\sqrt x\log x}>0$$ holds for arbitrarily large $x$, and also at
infinitely many levels, as in the proof of Proposition~\ref{prop:Omega}. When $\beta>\frac32$, Lemma~\ref{lem:tail} gives $$\tau^K_\beta(x)=O(x^{1-\beta}/\log x)=o(x^{-1/2}/\log x).$$ Therefore, $C^K_\beta(x)$ fails infinitely often and this forces $\beta_c(K)\le\frac32$. Together with
Theorem~\ref{thm:upper}, this gives $\beta_c(K)=\frac32$.

For the last statement, note that Lemma~\ref{lem:tail} gives $$\tau^K_{3/2}(x)=\frac{2}{\sqrt x\log x}
+O\left(\frac{1}{\sqrt x(\log x)^2}\right).$$ By Theorem~\ref{thm:GRHasymp}, $C^K_{3/2}(x)$ is then equivalent to the inequality
$$-2-\sum_\gamma \frac{x^{i\gamma}}{\frac14+\gamma^2}<2+O(1/\log x).$$ If $S_K<4$, the left-hand side is at most $S_K-2<2$, and $C^K_{3/2}$ holds; if $S_K>4$, the $\limsup$ of the left-hand side is $S_K-2>2$, and
$C^K_{3/2}(x)$ fails infinitely often.
\end{proof}

\begin{remark}
When $K=\mathbb Q$, we have $$S_\mathbb Q=2+\gamma_{\mathbb Q}-\log4\pi=0.0461\ldots,$$ and the first statement of Theorem~\ref{thm:dichotomy} recovers the first half of Nicolas' theorem for large $m$. The proof demonstrates transparently where the
inequality comes from: the number $2$ is contributed by the squares of primes through $$\psi(t)-\vartheta(t)\sim\sqrt t.$$ 
The oscillating contribution of the zeros are dominated as a result of $S_\mathbb Q<2$. If $K$ is an imaginary quadratic field, then it is known under $\GRH$ from \cite{IMS} that
$$
\frac{L'}{L}(1,\chi_d)=O(\log_2|d|).
$$
Combining this with the representation of $S_K$ from Proposition 8.2, we arrive at
$$S_K=\log|d_K|+O(\log_2|d_K|)$$ under $\GRH$. Consequently, $S_K\rightarrow\infty$ as $|d_K|\rightarrow\infty$, and $S_K>2$ obviously holds for all but finitely many imaginary quadratic fields. For these fields, under
$\GRH$, nonvanishing at $1/2$ and linear independence, the statement ``$f_K(x)<1$ for all large $x$'' is false, so the literal analog of Nicolas' criterion is not equivalent to $\GRH_K$. Our threshold form $$\GRH_K\iff\beta_c(K)\ge\frac32$$ of
Corollary~\ref{cor:GRHcrit} seems to be the correct replacement to remedy this failure.
\end{remark}

\subsection*{Numerical evidence}
For the six quadratic fields in Table~\ref{tab:num}, we computed $f_K(x)$ at every level $x\le3\cdot10^7$, using the splitting of rational primes to list the prime ideals: a prime $p$ with $\chi(p)=1$ gives two prime ideals of norm $p$, a ramified prime gives one prime ideal of norm $p$, and an inert prime gives one prime ideal of norm $p^2$. The residue is $\kappa_K=L(1,\chi)$, given by the class number formula. It is possible to compute the central quantity of interest,
$$\frac{L'}{L}(1,\chi),$$ by partial summation in the case of small discriminants. However, in the case of $d_K=-163$ and $d_K=-1000003$, we used the formula
$$\frac{L'}{L}(1,\chi)=\gamma_{\mathbb Q}+\log2\pi-\frac1{L(0,\chi)}\sum_{a=1}^{q-1}\chi(a)\log\Gamma\left(\frac aq\right),$$ which is valid for all odd primitive real Dirichlet characters $\chi$ modulo $q$. This equation follows by applying the functional equation and Lerch's formula
for $L'(0,\chi)$; for $d_K=-163$, we found that the two methods were in agreement up to ten digits. For interesting spectral geometric aspects of Lerch type formulas and regularized determinants in mathematical physics, see the influential work of Avdispahi\'c, Friedman, Jorgenson and Smajlovi\'c \cite{AJS, FJS, JS}.

In every case, the observed values of $\sqrt x\log x\log f_K(x)$ lie in the interval $[-2-S_K,-2+S_K]$ predicted by Theorem~\ref{thm:GRHasymp}, up to the error term $O(1/\log x)$. For the four fields with
$S_K<2$ the Nicolas type inequality $f_K(x)<1$ holds at every level $x\ge10^3$. For $\mathbb Q(\sqrt{-163})$, the last imaginary quadratic field with class number 1, where $\chi(p)=-1$ for every prime $p<41$ and $S_K\approx7.75$, the values stay near the top of the predicted
interval, and $f_K(x)>1$ at every level $9350\le x\le3\cdot10^7$. For $\mathbb Q(\sqrt{-1000003})$, whose class number is $105$, we found $S_K\approx15.0$, and $f_K(x)>1$ at about $60\%$ of the levels.

\begin{table}[h]
\centering
\small
\begin{tabular}{lrrrcc}
\toprule
$K$ & $d_K$ & $\gamma_K$ & $S_K$ & range of $\sqrt x\log x\log f_K(x)$ & levels with $f_K>1$\\
 & & & & ($10^6\le x\le3\cdot10^7$) & ($10^3\le x\le 3\cdot10^7$)\\
\midrule
$\mathbb Q$ & $1$ & $0.5772$ & $0.0462$ & $[-2.055,-1.979]$ & none\\
$\mathbb Q(i)$ & $-4$ & $0.8228$ & $0.2018$ & $[-2.123,-1.884]$ & none\\
$\mathbb Q(\sqrt{-3})$ & $-3$ & $0.9455$ & $0.1594$ & $[-2.091,-1.958]$ & none\\
$\mathbb Q(\sqrt5)$ & $5$ & $1.4049$ & $0.2027$ & $[-2.134,-1.942]$ & none\\
$\mathbb Q(\sqrt{-163})$ & $-163$ & $2.7455$ & $7.7547$ & $[3.922,5.029]$ & all $x>9349$\\
$\mathbb Q(\sqrt{-1000003})$ & $-1000003$ & $2.0035$ & $14.992$ & $[-0.475,3.461]$ & $60\%$\\
\bottomrule
\end{tabular}
\caption{Nicolas functions of quadratic fields. For $\mathbb Q$ the levels are the primes.}\label{tab:num}
\end{table}

\section{Concluding remarks}

In the language of bosonic systems, the results of this paper say the following. The generalized Riemann hypothesis for a number field without real zeros in $(\frac12,1)$ and with a vertical zero-free strip amounts to the statement that
the critical inverse temperature $\beta_c(K)$ is at least $\frac32$, and more generally, each quasi-Riemann hypothesis $\RH_K(\theta)$ is equivalent to the statement $\beta_c(K)\ge2-\theta$. When the generalized Riemann hypothesis holds,
whether a transition occurs at $\beta_c(K)=\frac32$ or no transition occurs at all is decided by the arithmetic invariant $S_K$, that is, by the Euler--Kronecker constant of $K$. This is closely analogous to the role of
the zeros near the real axis in the Chebyshev bias phenomenon studied by Rubinstein and Sarnak \cite{RS2}. The existence of an exceptional real zero to the right of all non-real zeros suppresses every transition in the corresponding system.

Our results initiate new venues for research on such connections to physical systems, but several questions remain open. First, we are unable to predict the behaviour of $\beta=\beta_c(K)$ itself when the generalized Riemann hypothesis fails. Second, proving an implication of the type
$$\RH_K(\theta^*)\Rightarrow\GRH_K$$ for an explicit $\theta^*>\frac12$ would be very beneficial since it would be equivalent to excluding $$\beta_c(K)\in\left[2-\theta^*,\frac32\right).$$ 
We can perfectly translate between the location of zeros and critical temperatures, but they give no a priori
restriction on the exact nature of $\beta_c(K)$. Over function fields, an amplification of this kind is provided by the tensor power trick in Deligne's \cite{Del} proof of the Weil conjectures, and an analog for primon systems would be of
great interest. Finally, the criteria of this article involve $\zeta_K$ only for real $\beta>1$, as do the classical criteria of Riesz \cite{Ri} and Hardy and Littlewood \cite{HL}; see \cite{AGM1,AGM2} for recent work in that direction. It would be very welcome to extend such  criteria to more general families of zeta functions than the ones arising from number fields. A promising project along such lines could build on the Selberg class. Let us refer the reader to the papers \cite{MS, OS1, OS2, Smaj} for recent progress on the equivalent conditions for $\GRH$ in the case of the Selberg class. Since our threshold $3/2$ generally characterizes $\GRH_K$ in case there are no real zeros between $1/2$ and $1$, it would be interesting to explore whether other physically oriented conditions for the Riemann hypothesis could be elevated to such generality. Concerning this, we should mention the recent work of Yakaboylu \cite{Yaka1, Yaka2} on the extension of the notorious Hilbert-P\'olya conjecture about the existence of a self-adjoint Hamiltonian with eigenvalues capturing the nontrivial zeros of the Riemann zeta function to the family of all $L$-functions admitting a Mellin type representation and a functional equation. 

\section*{Data Availability}
There is no data associated with this manuscript.

\section*{Declarations}

\subsection*{Competing Interests Statement}
The author declares that he has no competing interests regarding this research.

\end{document}